\documentclass[11pt,a4paper]{article}
\usepackage[margin=26mm,headheight=15pt]{geometry}
\usepackage{amsmath,amssymb,amsthm,mathtools,microtype,xcolor,fancyhdr}
\definecolor{ink}{RGB}{22,65,88}
\usepackage[colorlinks,linkcolor=ink,citecolor=ink,urlcolor=ink]{hyperref}
\hypersetup{pdftitle={Stability estimates for inverse acoustic scattering problems from multifrequency far-field data},pdfsubject={Full-aperture and backscattering measurements in three dimensions}}
\fancypagestyle{first}{\fancyhf{}\fancyfoot[C]{\small\thepage}}
\newtheorem{theorem}{Theorem}[section]
\newtheorem{lemma}[theorem]{Lemma}
\newtheorem{proposition}[theorem]{Proposition}
\newtheorem{corollary}[theorem]{Corollary}
\numberwithin{equation}{section}
\newcommand{\AK}{\mathcal A}
\newcommand{\HK}{\mathcal K}
\newcommand{\Ccal}{\mathcal C}

\newcommand{\supp}{\operatorname{supp}}
\newcommand{\eps}{\varepsilon}
\newcommand{\R}{\mathbb R}
\newcommand{\Sph}{\mathbb S^2}
\newcommand{\dd}{\,\mathrm d}
\DeclareMathOperator{\diver}{div}
\allowdisplaybreaks[2]
\newcommand{\Ncal}{\mathcal N}
\newcommand{\Vcal}{\mathcal V}
\newcommand{\Ocal}{\mathcal O}

\newcommand{\Obs}{\mathcal D}
\newcommand{\Tr}{\mathcal T}
\theoremstyle{definition}
\newtheorem{assumption}{Assumption}
\theoremstyle{remark}
\newtheorem*{remark}{Remark}
\begin{document}
\thispagestyle{first}
\begin{center}
{\LARGE\bfseries Stability estimates for inverse acoustic scattering problems
from multifrequency far-field data in three dimensions\par}
\vspace{1.2em}

{\large\bfseries Tianjiao Wang$^{1}$\par}

\vspace{0.8em}

{\small
$^{1}$Liu Bie Ju Centre for Mathematical Sciences, City University of Hong
Kong, Kowloon, Hong Kong, China.\\[6pt]
\textit{Email:}
\href{Tianjiao.Wang@cityu.edu.hk}{Tianjiao.Wang@cityu.edu.hk}\\[4pt]
\par}
\end{center}
\begin{abstract}
We study the recovery of a sound speed in three dimensions from far fields measured at
wavenumbers $0<k<K$. For compact smooth families of nontrapping acoustic metrics we obtain a
full-aperture estimate with a linear data term in a negative Sobolev norm. In $L^2$ the data
term has any fixed H\"older exponent below one. We obtain a linear $L^2$ data term on an open
dense class of nontrapping speeds and also when a smooth function strictly orders the
self-intersections of a ray relative to the midpoint of each loop. A radial example with
conjugate points satisfies the ordering condition even though every pair of directions
realizing a particular covector has a second meeting. For backscattering alone we obtain a
linear data term for speeds close to one in $C^9$. In each case the remainder is a negative
power of $K+\sqrt{K\log(3+\delta^{-2})}$, where $\delta$ bounds the data discrepancy. The
proof combines quantitative continuation of causal signals with estimates for the wave fields
on bounded time intervals.
\end{abstract}
\section{Introduction}\label{sec:intro}
\subsection{Scattering model and measurements}
Let $X=\overline B_R\subset\R^3$ be a fixed closed ball.
A smooth positive sound speed $c$ is equal to one outside $X$.
Write $n=c^{-2}$ and $g_c=n\,dx^2$. The total field for a plane wave of
direction $d\in\Sph$ and wavenumber $k>0$ satisfies
\begin{equation}\label{helm}
 (\Delta+k^2n)u_c=0,\qquad u_c=e^{ikx\cdot d}+u_c^s
 \quad\text{in }\R^3 .
\end{equation}
The scattered field satisfies the outgoing Sommerfeld condition
$\lim_{\rho\to\infty}\rho(\partial_\rho-ik)u_c^s(\rho\hat x,d,k)=0$
uniformly in $\hat x\in\Sph$. Our far-field normalization is
\[
 u_c^s(x,d,k)=\frac{e^{ik|x|}}{|x|} A_c(\hat x,d,k)
       +O(|x|^{-2}),\qquad \hat x=x/|x|.
\]
For two speeds let $n_j=c_j^{-2}$, $q=n_1-n_2$ and $A_{12}=A_{c_1}-A_{c_2}$.
We ask how the error of recovery changes as the available band $(0,K)$
expands, with the prior class and the data tolerance held fixed.

We distinguish the two data discrepancies
\begin{align}
 e_K^2&=\int_0^K\frac{1}{1+k^2}
       \int_{\Sph\times\Sph}|A_{12}(\hat x,d,k)|^2
              \dd\hat x\,\dd d\,\dd k,\label{efull}\\
 b_K&=\sup_{0<k<K,\ d\in\Sph}|A_{12}(-d,d,k)|.\label{eback}
\end{align}
Surface measures are unnormalized. For a positive tolerance $\delta$ put
\begin{equation}\label{effective}
 L(\delta)=\log(3+\delta^{-2}),\qquad
 \HK(K,\delta)=K+\sqrt{K L(\delta)} .
\end{equation}
We define $L(0)=+\infty$ and $\HK(K,0)^{-r}=0$ for $r>0$. All spatial Sobolev norms
are on $\R^3$ unless otherwise specified.

We refer to the monograph \cite{CK} for the fixed-frequency inverse scattering problems.
For inverse obstacles problems, Kirsch and Kress \cite{KK}
proved uniqueness under Neumann or transmission conditions. For the medium in \eqref{helm} the link with potential
scattering is particularly direct. At a fixed $k>0$ one can write
\[
 \big(-\Delta+k^2(1-n)\big)u_c=k^2u_c.
\]
In three dimensions Ramm \cite{Ramm} proved that the fixed-energy
scattering amplitude for all incident and observation directions determines
a compactly supported potential. Novikov \cite{Nov} established uniqueness
for exponentially decreasing potentials. In the present proof we use
completeness of products of scattering solutions at one frequency to
remove a compact error in the full-aperture estimate
(Lemmas~\ref{lem:inj} and~\ref{lem:remove}). Recently, we \cite{LWXZ} obtained increasing stability estimates for inverse scattering problems from the fixed frequency data and proposed a numerical method to reconstruct the medium function from multi-static point-source measurements for both acoustic and elastic equation.

Even with full angular coverage, stability is limited. Stefanov \cite{Stef} obtained a logarithmic estimate for
fixed-energy potential scattering. For an inhomogeneous acoustic medium,
H\"ahner and Hohage \cite{HH} derived logarithmic estimates for near-field
and far-field data, using the $L^2(\Sph\times\Sph)$ norm in the latter
case. Further results include the global estimates of Isaev and Novikov
\cite{IN} and the variational source conditions of Hohage and Weidling
\cite{HW}. Isaev \cite{Isa} proved exponential instability for potential
scattering even when the energy ranges over a fixed interval. This raises
the quantitative question of how the stability bound improves as the
interval expands.

For a frequency-independent source in a homogeneous medium,
the full far field samples the Fourier transform of the source on spheres of
radius $k$. Increasing $K$ thus enlarges the ball of directly accessible
spatial frequencies. For boundary Cauchy data, Cheng, Isakov and Lu
\cite{CIL} combined quantitative analytic continuation in the wavenumber
with observability for the wave equation. Li and Yuan \cite{LY} obtained
increasing stability from Dirichlet data alone in two and three dimensions.
Entekhabi and Isakov \cite{EI} treated acoustic and elastic sources using
boundary measurements of pressure and displacement, respectively. And the
additional effect of a limited aperture was studied in \cite{BHS}.

As for the reconstruction of the coefficient from multi-frequency, we refer to \cite{BZZ} for the increasing stability results of recovering the Schr\"odinger potential from near-field or
far-field data in two and three dimensions. Then this result is extended to decaying global potentials in \cite{QXZ}.

For the inverse medium problem \eqref{helm}, the effective potential
$k^2(1-n)$ grows quadratically with the wavenumber, which prevents a
direct application of the high-frequency analysis developed for
frequency-independent potentials. In one dimension, Bao and Triki
\cite{BT} established increasing stability estimates for the
multifrequency inverse medium problem. Their analysis relies
essentially on a system of Riccati equations for the impedance
functions together with a truncated trace formula for the recovery
of the medium coefficient. Both ingredients exploit the
one-dimensional structure of the governing equation, making a
direct extension of their approach to higher dimensions difficult.
More recently, in two dimensions, Qiu et al.
\cite{QXXZ} established increasing stability estimates with a
Lipschitz data term for general nontrapping media and obtained
optimal stability estimates from high-frequency measurements
for simple metrics. A key ingredient in their analysis of
nontrapping media is the construction of a strictly convex
function, which provides an ordering of the repeated intersections
of geodesics and allows the corresponding contributions to be
eliminated in finitely many steps. However, the construction of such a strictly convex function in
\cite{QXXZ} relies on geometric properties specific to
two-dimensional manifolds, and its extension to general
three-dimensional nontrapping metrics is not straightforward.

In the present work, we develop a different approach based on
a microlocal decomposition of the measurement operator into
Fourier integral operators associated with distinct ray branches.
The key observation is that, at a fixed temporal frequency,
the spatial frequency associated with a returning branch is
strictly smaller than that associated with the principal branch.
By exploiting this frequency gap through a suitable temporal
weight, we control the contributions of the returning branches
without requiring a globally strictly convex function. This
yields an increasing stability estimate with a Lipschitz data
term in a negative Sobolev norm under the sole geometric
assumption of nontrapping. Furthermore, under either
Assumption~\ref{as:angle} or Assumption~\ref{as:order},
we eliminate the loss of derivatives and obtain an increasing
stability estimate with a Lipschitz data term in $L^2(\R^3)$.

\subsection{Geometric assumptions}\label{sec:geo}
We use Euclidean coordinates to identify vectors and covectors. In these coordinates
\[
 |v|_{g_c}=c(x)^{-1}|v|,\qquad
 |\xi|_{g_c^{-1}}=c(x)|\xi|,\qquad g_c=c^{-2}dx^2 .
\]
For $x\in\R^3$ and $v\in\Sph$, let $\gamma_c(t;x,v)$ solve
\begin{equation}\label{geod}
 \nabla^{g_c}_{\dot\gamma_c}\dot\gamma_c=0,\qquad
 \gamma_c(0;x,v)=x,\qquad \dot\gamma_c(0;x,v)=c(x)v .
\end{equation}
The metric is complete since it is Euclidean outside $X$. These geodesics have
unit $g_c$-speed. We use the relative $C^\infty$ topology on speeds with this common
exterior value, equivalently uniform convergence of all derivatives on $X$.

\begin{assumption}[Nontrapping]\label{as:nt}
For every $(x,v)\in\R^3\times\Sph$,
\[
 \lim_{t\to+\infty}|\gamma_c(t;x,v)|
 =\lim_{t\to-\infty}|\gamma_c(t;x,v)|=+\infty .
\]
\end{assumption}

Write $\Ncal$ for the speeds satisfying Assumption~\ref{as:nt}. The next two
conditions provide alternative ways of controlling repeated meetings of rays.

\begin{assumption}[Angular separation]\label{as:angle}
For each $(x,\nu)\in X\times\Sph$ there exists $w\in\nu^\perp$, $|w|<1/2$, such that,
with $v_\pm=\sqrt{1-|w|^2}\,\nu\pm w$,
\begin{equation}\label{angle}
 \big\{t\in\R:\gamma_c(t;x,v_+)=\gamma_c(-t;x,v_-)\in X\big\}=\{0\}.
\end{equation}
\end{assumption}

The parameter $w$ tilts the two directions while preserving the direction of
$v_++v_-$. It may vanish and need not depend continuously on $(x,\nu)$.

\begin{assumption}[Ordering of repeated intersections]\label{as:order}
There are an open neighborhood $U$ of $X$ and a real function
$\phi\in C^\infty(U)$ such that for every unit speed $g_c$-geodesic $\gamma$
and every $t>0$,
\begin{equation}\label{escape}
 x=\gamma(0)\in X,\qquad y=\gamma(t)=\gamma(-t)\in X
 \quad\Longrightarrow\quad \phi(y)>\phi(x).
\end{equation}
\end{assumption}

Define the two subclasses of nontrapping speeds by
\[
 \Vcal=\{c\in\Ncal:\text{Assumption~\ref{as:angle} holds}\},\qquad
 \Ocal=\{c\in\Ncal:\text{Assumption~\ref{as:order} holds}\}.
\]
\begin{remark}[Simple metrics and convexity]
For $R_1>R$ and $x\in B_{R_1}$ let $\tau_+(x,v)$ be the first positive
exit time from $B_{R_1}$ in the unit metric direction $v$. We call the ball
simple if its boundary is strictly convex, all exit times are finite and,
for each such $x$, the map
\[
 \exp^{g_c}_x:\{tv:|v|_{g_c}=1,\ 0\le t<\tau_+(x,v)\}
 \longrightarrow B_{R_1}
\]
is a diffeomorphism. After exit a straight exterior ray cannot reenter. Hence no
nonconstant segment joins a point of $X$ to itself. Taking $w=0$ in
\eqref{angle} works, and \eqref{escape} holds vacuously. Thus such speeds
belong to $\Vcal\cap\Ocal$.

More generally, if $\operatorname{Hess}_{g_c}\phi\ge\lambda g_c$ on $X$
for some $\lambda>0$, each segment in \eqref{escape} stays in $X$ by the
exterior geometry and
\[
 2(\phi(y)-\phi(x))=\int_{-t}^t(t-|u|)
 \operatorname{Hess}_{g_c}\phi(\dot\gamma(u),\dot\gamma(u))\,\dd u
 \ge\lambda t^2 .
\]
Assumption~\ref{as:order} only requires the resulting strict inequality at returns.
Appendix~\ref{app:radial} gives an example in $\Ocal\setminus\Vcal$.
\end{remark}

\subsection{Main results}
We write $H^s_X=\{f\in H^s(\R^3):\supp f\subset X\}$, with the inherited norm.
All constants in the following estimates are independent of $K$ and of the two
speeds within the indicated family. The compact family in the full-aperture
estimates always carries the topology specified in Section~\ref{sec:geo}.

\begin{theorem}[Nontrapping media]\label{th:nt}
For every compact $\Ccal\subset\Ncal$ there is an integer $m\ge1$ such that for every $N>0$,
every $c_1,c_2\in\Ccal$ and $K\ge2$,
\begin{equation}\label{weak}
 \|q\|_{H^{-m}(\R^3)}\le C_N\big[e_K+\HK(K,e_K)^{-N}\big].
\end{equation}
For every $0<\theta<1$ and $r>0$,
\begin{equation}\label{strong}
 \|c_1-c_2\|_{L^2(\R^3)}\le C_{\theta,r}\big[e_K^\theta+\HK(K,e_K)^{-r}\big].
\end{equation}
The constants may depend on $R$ and $\Ccal$. No uniformity as $\theta\uparrow1$ is asserted.
\end{theorem}

\begin{theorem}[Linear data term in $L^2$]\label{thm:full}
The class $\Vcal$ is relatively open and dense in $\Ncal$. For every compact
$\Ccal\subset\Vcal\cup\Ocal$ and every integer $r\ge2$,
\begin{equation}\label{est}
 \|c_1-c_2\|_{L^2(\R^3)}\le C_{r,\Ccal,R}\big[e_K+\HK(K,e_K)^{-r}\big],
 \qquad c_1,c_2\in\Ccal,\quad K\ge2.
\end{equation}
Different members of the family may satisfy different conditions.
\end{theorem}

Theorem~\ref{thm:full} requires Assumption~\ref{as:nt} and at least one of
Assumptions~\ref{as:angle} and~\ref{as:order} for each speed. The density
assertion alone gives no uniform estimate at a speed outside these classes.
Backscattering has only one independent angular variable. We use a separate
smallness hypothesis in that experiment.
\begin{theorem}[Backscattering data]\label{thm:back}
There exist $\eps_0>0$ and $C>0$ depending only on $R$ such that,
if $c_j-1\in C_c^\infty(B_R)$ and
\[
 \eps=\max_{j=1,2}\|c_j-1\|_{C^9(\R^3)}\le\eps_0,
\]
then for every $K\ge2$,
\begin{equation}\label{backresult}
 \|c_1-c_2\|_{L^2(\R^3)}\le C\big[b_K+\HK(K,b_K)^{-3}\big].
\end{equation}
Both the neighborhood and the constant are independent of $K$.
\end{theorem}

The two norms describe different experiments. Restriction to
$\hat x=-d$ is unbounded on $L^2(\Sph\times\Sph)$ in \eqref{efull}.
All frequency measurements in \eqref{backresult} are on this restriction.

In this experiment the two angles coincide in the product identity. Our argument estimates
the leading pulse and its remainder separately. All three theorems remain valid with the
discrepancy replaced by an upper bound by monotonicity.
\begin{corollary}\label{cor:rates}
Under the hypotheses of Theorem~\ref{thm:full}, for every $a,\beta>0$,
\[
 \|c_1-c_2\|_{L^2(\R^3)}\le C_{a,\beta}
 \big[e_K+K^{-a}L(e_K)^{-\beta}\big].
\]
Under those of Theorem~\ref{thm:back},
\[
 \|c_1-c_2\|_{L^2(\R^3)}\le C\big[b_K+K^{-3/2}L(b_K)^{-3/2}\big].
\]

Under Theorem~\ref{th:nt} the first bound holds with $e_K^\theta$ in place of its linear term
for each fixed $0<\theta<1$, with a constant also depending on $\theta$. In each experiment
equality of the measured data implies equality of the two speeds.
\end{corollary}
\begin{proof}
Use $\HK(K,\delta)\ge\sqrt{KL(\delta)}$, choosing an integer
$r\ge\max(2,2a,2\beta)$ in the first estimate. The zero-error case
follows by taking positive tolerances tending to zero.
\end{proof}

For fixed $r$ and $L=L(\delta)$, the remainder is comparable to $\min\{K^{-r},(KL)^{-r/2}\}$. Thus one recovers the full
$K^{-r}$ decay at fixed tolerance as $K$ increases, while at a fixed
bandwidth the bound tends to zero with the error. Increasing $r$ in the
full-aperture bounds uses higher prior seminorms. We make no claim of optimality.

\subsection{Microlocal approach and outline of the proof}

Our approach to the full-aperture problem starts from an exact identity
that relates the difference of the far fields to the product of two
scattering solutions, one for each medium. In the time domain, a key
difficulty is that two rays may meet at several points that give rise
to the same singularity in the data. We decompose the localized
measurement operator into Fourier integral operators (FIOs) associated
with these different meetings. Although the data determine only the
sum of their contributions, a gap in spatial frequency allows us to
control the returning branches under the nontrapping assumption alone.

Related microlocal methods have been developed in seismic imaging.
In their analyses of linearized seismic inversion, ten Kroode, Smit
and Verdel \cite{KSV} and Stolk \cite{Stolk} studied how caustics and
multiple propagation paths affect the recovery of singularities.
In anisotropic elastic media, Stolk and de Hoop \cite{SdH} decomposed
the canonical relation into local branches and analyzed the compositions
of the corresponding operators.

The interaction of different branches also plays a central role in
geodesic tomography. For the geodesic X-ray transform with fold caustics,
Stefanov and Uhlmann \cite{SUfold} decomposed the normal operator into a
pseudodifferential operator and an FIO associated with conjugate points.
Holman and Uhlmann \cite{HU} obtained a related decomposition with
several FIO terms. On surfaces, Monard, Stefanov and Uhlmann \cite{MSU}
showed how singularities at conjugate points can cancel in the data.
For the recovery of wave speed from boundary measurements, Bao and
Zhang \cite{BZ} analyzed the effects of caustics using a matrix-weighted
geodesic X-ray transform.

This paper is organized as follows. Section~\ref{sec:pre} derives the exact identity and its causal
representation. The spatial estimates require a bounded time window,
whose application mixes measured and unmeasured frequencies.
Section~\ref{sec:cont} continues the unwindowed signal into the upper
half-plane and then controls its Fourier transform after localization
in time. Section~\ref{sec:full} combines this bound with the branch
estimates for full-aperture data. In backscattering the two directions
coincide, so the two angular covectors are no longer separately available.
Section~\ref{sec:back} uses the progressive wave expansion of Stefanov
and Uhlmann \cite{SU} to compare the leading pulse with a generalized
Radon transform. Appendix~\ref{app:dense} proves the density assertion
in Theorem~\ref{thm:full}. Appendix~\ref{app:radial} gives a radial
example distinguishing the two geometric conditions.

\section{From the far field to a causal signal}\label{sec:pre}
\subsection{An exact identity for two media}
For $f\in L^2(\R^3)$ supported in $X$ and $d_1,d_2\in\Sph$, let
$u_j(x)=u_{c_j}(x,d_j,k)$ and set
\[
 \Tr_{12}f(k,d_1,d_2)=\int_X f(x)u_{c_1}(x,d_1,k)u_{c_2}(x,d_2,k)\dd x .
\]
Write $V_j=n_j-1$, $u_{j}^{\mathrm{in}}(x)=e^{ikx\cdot d_j}$ and let $R_0(z)$
denote convolution against $e^{iz|x|}/(4\pi|x|)$ on compactly
supported inputs. The outgoing volume equation and the far-field
formula give
\[
 u_j=u_{j}^{\mathrm{in}}+k^2R_0(k)(V_j u_j),\qquad
 \frac{4\pi}{k^2}A_{c_j}(-d_i,d_j,k)=\int_X u_{i}^{\mathrm{in}} V_j u_j\dd x .
\]
For a single contrast $V$ the last integral is symmetric in the
directions. Indeed, substituting $u_{i}^{\mathrm{in}}=u_i-k^2R_0(k)(Vu_i)$ with both
waves in the same medium gives two symmetric bilinear forms.
Consequently we can write the difference using $u_{2}^{\mathrm{in}}V_1u_1-u_{1}^{\mathrm{in}}V_2u_2$.
Substitution of the two volume equations now cancels the double
integrals by symmetry of the free kernel and gives
\begin{equation}\label{exact}
 A_{12}(-d_2,d_1,k)=\frac{k^2}{4\pi}\Tr_{12}q(k,d_1,d_2).
\end{equation}
The product in \eqref{exact} is bilinear in the two total fields.

\subsection{Time-domain representation}
Following \cite{SU}, let $U_j$ be the wave for $n_j\partial_t^2-\Delta$ with incoming pulse
$\delta(t-x\cdot d_j)$. For $h(t)=t_+^2/2$, write $U_j=\partial_t^3 w_j$,
where $w_j=h(t-x\cdot d_j)+v_j^{\mathrm{sc}}$ and
\[
 (n_j\partial_t^2-\Delta)v_j^{\mathrm{sc}}=(1-n_j)H(t-x\cdot d_j),\qquad
 v_j^{\mathrm{sc}}=0\quad(t<-R).
\]
Here $H$ denotes the Heaviside function. Convolution below is in time only.
Define distributions on $Y=\R_s\times\Sph\times\Sph$ by
\begin{align}
 \mathcal W_{12}f(s,d_1,d_2)&=\int_X f(x)(w_1*w_2)(s,x)\dd x,\nonumber\\
 \Obs_{12}f&=\partial_s^7 \mathcal W_{12}f
 =\partial_s\int_X f(x)(U_1*U_2)(s,x)\dd x.\label{D}
\end{align}
The expression in terms of $\mathcal W_{12}$ defines the distribution in
\eqref{D}. The equivalent pulse expression can first be read after
regularizing the incident signals in time. All convolutions have
a common lower bound on the time supports for $x\in X$.

\subsection{Energy estimates and boundary values}
The energy inequality gives $\|\nabla v_j^{\mathrm{sc}}(t)\|_{L^2(\R^3)}+\|\partial_t v_j^{\mathrm{sc}}(t)\|_{L^2(\R^3)}
\le C(t+R)$ for $t\ge-R$. Sobolev embedding into $L^6$ yields
$\|w_j(t)\|_{L^4(X)}\le C(1+|t|)^2$. Both factors vanish on $X$ for
$t<-R$, so the interval of integration for $s\ge-2R$ is $[-R,s+R]$.
Thus, uniformly in the angles,
\begin{equation}\label{poly}
 |\mathcal W_{12}f(s,d_1,d_2)|\le C(1+|s|)^5\|f\|_{L^2(\R^3)} .
\end{equation}
This also defines \eqref{D} by density from smooth $f$.

In particular $\mathcal W_{12}f$ vanishes for $s<-2R$. All constants here
use only the support and positive upper and lower speed bounds.
We use $\widehat v(k)=\int_\R e^{iks}v(s)\dd s$, with inverse factor
$(2\pi)^{-1}$. In the open upper half-plane the transform of $w_j$
restricted to $X$ equals $(-iz)^{-3}u_j(z)$. In fact the transformed
scattered part lies in $H^1(\R^3)$ by the energy estimate and time
integration. Its equation gives the volume equation with decaying
kernel $R_0(z)$. The homogeneous decaying problem has only the zero
solution by the imaginary part of the energy identity when
$\operatorname{Re}z\ne0$, and by coercivity when $z$ is purely imaginary.
On a bounded ball the free kernel is square integrable in the two spatial
variables, locally uniformly in $z$, together with each fixed $z$-derivative.
Thus the volume operator on that ball is compact and holomorphic
in $z$. Invertibility on the real line follows from outgoing uniqueness
for $k>0$, conjugation for $k<0$ and the identity operator at zero.
The solutions converge locally uniformly in the real frequency and
angles in $L^2$ on a larger ball, hence in $L^4(X)$ by interior elliptic
regularity. Since $(-iz)^7(-iz)^{-6}=-iz$, the distributional boundary
value from \eqref{poly} agrees on every bounded real interval with
\begin{equation}\label{hat}
 \widehat{\Obs_{12}f}(k,d_1,d_2)=-ik \Tr_{12}f(k,d_1,d_2),\qquad
 \widehat{\Obs_{12}q}=-4\pi i\,A_{12}(-d_2,d_1,k)/k\quad(k>0).
\end{equation}
The first identity extends through zero with the negative-frequency waves
defined by conjugation. For real $q$ the negative-frequency data are
determined by the positive ones. Uniformly for $|k|\le a_0$, with $a_0>0$
small and fixed, the volume equation is a Neumann series in $L^\infty(X)$.
Consequently $|\widehat{\Obs_{12}f}|\le C|k|\|f\|_{L^2(\R^3)}$ there.

In particular no additional distribution supported at zero occurs.

For backscattering set $d_1=d_2=d$ in the incident waves before applying
\eqref{D}. This defines a distribution on $Y_b=\R_s\times\Sph$.
\section{Finite bandwidth and localization in time}\label{sec:cont}
\subsection{A common data space and the measured band}\label{sec:band}
For the full experiment let $\Omega=\Sph\times\Sph$ with product
surface measure, and for backscatter let $\Omega=\Sph$.
Let $\AK(k)$ denote $A_{12}(-d_2,d_1,k)$ or $A_{12}(-d,d,k)$,
respectively. Write $\Obs=\Obs_{12}q$ in the corresponding angular variables.
For $K\ge2$ let $\delta_K>0$ bound $e_K$ or $b_K$, respectively. Then
\begin{equation}\label{both}
 \int_0^K\frac{\|\AK(k)\|_{L^2(\Omega)}^2}{1+k^2}\dd k
 \le C\delta_K^2 .
\end{equation}
For backscatter this uses $\int_0^\infty(1+k^2)^{-1}\dd k=\pi/2$.
We allow constants to depend on a uniform prior bound for $\|q\|_{L^2(\R^3)}$.

Choose a smooth even function $\psi$ supported in $(-1,1)$ with
$0\le\psi\le1$ and $\psi=1$ on $[-1/2,1/2]$.
For $U>0$ define the temporal cutoff by $\widehat{S_U v}(k)=\psi(k/U)\widehat v(k)$.
A time window $\chi(s,\omega)$ is smooth with fixed compact time support
and uniform bounds for its derivatives. It may include a smooth angular
cutoff in a local chart. We always use charts with angular coordinates
independent of $s$.

\begin{lemma}[Real-frequency estimates]\label{reallemma}
For $0<\kappa<\min(1,a_0)$ and every positive integer $N$,
\begin{align}
 \|S_K \Obs\|_{L^2(\R\times\Omega)}
  &\le C\kappa^{3/2}\|q\|_{L^2(\R^3)}+C_\kappa\delta_K,\label{real}\\
 \|S_{K/4}\chi(1-S_K)\Obs\|_{L^2(\R\times\Omega)}
  &\le C_{N,\chi}K^{-N}\|q\|_{L^2(\R^3)}.\label{spill}
\end{align}
\end{lemma}
\begin{proof}
By \eqref{hat}, Plancherel and the estimate near zero, the square of
the first norm is bounded by
\[
 C\int_0^\kappa k^2\|q\|_{L^2(\R^3)}^2\dd k+
 C\int_\kappa^K k^{-2}\|\AK(k)\|_{L^2(\Omega)}^2\dd k .
\]
Use $k^{-2}\le(1+\kappa^{-2})(1+k^2)^{-1}$ in the second integral
and apply \eqref{both}. To prove \eqref{spill}, fix the angles.
The Fourier transform of $\chi(1-S_K)\Obs$ at $|k|\le K/4$ pairs
$\widehat{\Obs}(\lambda)$ with a constant times
$(1-\psi(\lambda/K))\widehat\chi(k-\lambda)$.
On its support $|\lambda|\ge K/2$ and $|k-\lambda|\ge|\lambda|/2$.
Thus each fixed Schwartz seminorm of this test function is
$O(K^{-P})$ for any prescribed $P$, uniformly in $k$ and the angles.
By \eqref{D} and \eqref{poly}, the distribution is bounded by $C\|q\|_{L^2(\R^3)}$
times a fixed finite sum of such seminorms. Taking $P>N+1$ absorbs
the length of the output band.
\end{proof}

\subsection{From integrated data to a horizontal line}
For $z=v+iy$, $y>0$, the $L^2(\Omega)$-valued transform
$\widehat{\Obs}(z)$ is holomorphic by \eqref{poly}. Define
\[
 G(z)=\frac{e^{2iRz}\widehat{\Obs}(z)}{(z+i)^7}.
\]
The shift accounts for the lower end $-2R$ of the support. In particular
\begin{equation}\label{growth}
 \|G(v+iy)\|_{L^2(\Omega)}
 \le C \|q\|_{L^2(\R^3)}\int_0^\infty(1+t)^5e^{-yt}\dd t
 \le C \|q\|_{L^2(\R^3)}(y^{-1}+y^{-6}).
\end{equation}
The first inequality uses $|z/(z+i)|\le1$. The same bound applies
to any scalar component against a unit vector in $L^2(\Omega)$.

\begin{lemma}\label{horizontal}
There are constants $C>0$ and $\alpha\in(0,1)$ independent of $K\ge2$
such that for $J_K=[3/4,K-1/4]$,
\[
 \sup_{u\in J_K}\|G(u+i)\|_{L^2(\Omega)}\le C\delta_K^\alpha .
\]
\end{lemma}
\begin{proof}
Fix $u\in J_K$, $a=1/8$ and the rectangle
$Q_u=\{z:|\operatorname{Re}z-u|<a,\ 0<\operatorname{Im}z<2\}$.
Its bottom $E_u=(u-a,u+a)$ lies in $(1/2,K)$. Set
$P_u(z)=[(z-u-a)(z-u+a)]^6$.
By \eqref{growth}, $P_uG$ is uniformly bounded on the vertical
sides and the top. On the bottom, \eqref{hat} and \eqref{both} give
\begin{equation}\label{bottom}
 \int_{E_u}\|P_u(v)G(v)\|_{L^2(\Omega)}^2\dd v
 \le C\int_{E_u}\frac{\|\AK(v)\|_{L^2(\Omega)}^2}{1+v^2}\dd v
 \le C\delta_K^2 .
\end{equation}

Let $\nu$ be harmonic measure at $u+i$ in $Q_u$. Translation shows
that $\alpha=\nu(E_u)$ is a fixed number in $(0,1)$. Moreover
$\nu|_{E_u}\le \pi^{-1}\dd v$. To see this, take nonnegative continuous
boundary values compactly supported on the bottom, extend by zero
on the rest of the real line and compare the harmonic extension in the
rectangle to the Poisson extension in the upper half-plane. The maximum
principle and the half-plane Poisson kernel at height one give the claim.

For a unit vector $h\in L^2(\Omega)$ set
$w(z)=\langle P_u(z)G(z),h\rangle_{L^2(\Omega)}$, using the convention linear in
the first variable. The boundary values are continuous for this fixed
rectangle by Section~\ref{sec:pre}. Subharmonicity and Jensen's inequality
with the probability measure $\nu|_{E_u}/\alpha$ imply
\[
 \log |w(u+i)|\le C+
 \frac{\alpha}{2}\log\left(\alpha^{-1}\int_{E_u}|w(v)|^2\dd\nu(v)\right)
 \le C+\alpha\log\delta_K .
\]
At zeros one may first use $\frac12\log(|w|^2+\eta)$ and let $\eta$
decrease to zero. Since $|P_u(u+i)|$ is fixed and positive, taking the
supremum in $h$ proves the assertion. This step requires no pointwise
control of the full-aperture error at individual real frequencies.
\end{proof}

\subsection{Continuation and recovery of time-windowed data}
\begin{lemma}\label{continuation}
Fix $r>0$ and a time window $\chi$. There are $h_0>0$ and $B_0>0$
such that if $0<\delta_K$, $L=L(\delta_K)\ge B_0K$ and
$T=h_0\sqrt{KL}$, then $T\ge K$ and
\begin{equation}\label{largeT}
 \|\widehat{\chi \Obs}\|_{L^2((-T,T)\times\Omega)}\le C_{r,\chi}T^{-r}.
\end{equation}
The constants can be chosen simultaneously for finitely many windows.
\end{lemma}
\begin{proof}
By \eqref{growth} the function $G$ is bounded above the line $y=1$.
Apply the two-constants theorem to each scalar component there, with
the small bound from Lemma~\ref{horizontal} on $J_K+i$. Equivalently,
use the harmonic majorant of its logarithm with the two constant
boundary values. For $L$ sufficiently large, $|\log\delta_K|\ge cL$.
The Poisson formula therefore gives, for $\sigma>1$,
\[
 \|G(v+i\sigma)\|_{L^2(\Omega)}\le C\exp\left(-cL
  \int_{J_K}\frac{\sigma-1}{(v-u)^2+(\sigma-1)^2}\dd u\right).
\]
For $|v|\le 2T$, $T\ge K$ and $2\le\sigma\le T$, we have $|J_K|=K-1\ge K/2$, so the integral is
bounded below by $cK\sigma/T^2$. Consequently
\begin{equation}\label{upper}
 \|\widehat{\Obs}(v+i\sigma)\|_{L^2(\Omega)}\le C(1+T)^7
       \exp(2R\sigma-c LK\sigma/T^2).
\end{equation}
For all $v$ we also have the prior estimate
\[
 \|\widehat{\Obs}(v+i\sigma)\|_{L^2(\Omega)}\le C \|q\|_{L^2(\R^3)}(1+|v|+\sigma)^7 e^{2R\sigma}.
\]

Let $\chi_\sigma=e^{\sigma s}\chi$, $\supp_s\chi\subset[-A,A]$.
For each integer $N>0$, integration by parts gives
\[
 \|\widehat{\chi_\sigma}(w,\cdot)\|_{L^\infty(\Omega)}
  \le C_N e^{(A+1)\sigma}(1+|w|)^{-N}.
\]
Here a polynomial in $\sigma$ has been absorbed into $e^\sigma$.
The identity $\chi \Obs=\chi_\sigma(e^{-\sigma s}\Obs)$ yields
\begin{equation}\label{shift}
 \widehat{\chi \Obs}(k)=\frac1{2\pi}\int_\R
       \widehat{\chi_\sigma}(k-v,\cdot)\,\widehat{\Obs}(v+i\sigma)\dd v ,
\end{equation}
where the first factor acts by multiplication on $L^2(\Omega)$. The convolution
is absolutely convergent in $L^2(\Omega)$ by the preceding estimates. For
$|k|\le T$ split it at $|v|=2T$. The inner portion has norm at most
\[
 C T^7\exp\big((A+1+2R-c/h_0^2)\sigma\big)
\]
by \eqref{upper}. On the outer portion $|k-v|\ge|v|/2$, giving
$C_N \|q\|_{L^2(\R^3)} e^{(A+1+2R)\sigma}T^{8-N}$ for $N>8$.
Choose $\sigma=\log T$, then $h_0$ sufficiently small and $N$ sufficiently
large so both powers of $T$ are at most $-r-1$.
Finally choose $B_0$ so that $T\ge\max(K,e^2)$ and the smallness
requirement on $\delta_K$ holds. Integration over $|k|\le T$ proves
\eqref{largeT}.
\end{proof}

\subsection{A bound for time-localized data}
\begin{proposition}\label{reduction}
Fix finitely many windows $\chi_\ell$, a number $N>0$ and $\eta_0>0$. Take $m=0$ in either
experiment, or a nonnegative integer $m$ in the full-aperture experiment on a compact smooth
family. For any positive data bound $\delta_K$ as in Section~\ref{sec:band} there is a common $U\asymp\HK(K,\delta_K)$ such that
\begin{equation}\label{window}
 \sum_\ell\|S_U(\chi_\ell\Obs)\|_{L^2(\R\times\Omega)}
 \le \eta_0\|q\|_{H^{-m}(\R^3)}+
 C_{\eta_0,N,m}\big(\delta_K+U^{-N}\big).
\end{equation}
The constants may depend on the prior family and windows. The bound and the comparison of the two cutoffs are uniform in $K$ and $\delta_K$.
\end{proposition}
\begin{proof}
Near zero frequency the volume equation and interior elliptic estimates on nested balls give
uniform $H^m$ bounds on the products $u_1u_2$ multiplied by a cutoff equal to one near $X$.
For $m>0$ the required coefficient derivatives are bounded on the compact family. Thus
\eqref{hat} gives
\[
 \|\widehat{\Obs}(k)\|_{L^2(\Omega)}\le C_m |k|\|q\|_{H^{-m}(\R^3)},\qquad |k|\le a_0.
\]
Repeating the split in \eqref{real} replaces $\|q\|_{L^2(\R^3)}$ there by $\|q\|_{H^{-m}(\R^3)}$, with a constant
depending on $m$. For $L(\delta_K)<B_0 K$ take $U=K/4$ and insert $S_K+(1-S_K)$ before $\Obs$.
Bound the first term by the modified \eqref{real} and the other by \eqref{spill} with an
integer at least $N$. In particular,
\[
 \sum_\ell\|S_{K/4}(\chi_\ell\Obs)\|_{L^2(\R\times\Omega)}
 \le C_m\kappa^{3/2}\|q\|_{H^{-m}(\R^3)}
      +C_\kappa\delta_K+C_N K^{-N}\|q\|_{L^2(\R^3)} .
\]
The prior controls the last factor. Choose $\kappa$
small enough for the coefficient of the weak norm to be at most $\eta_0$ after summation. Here
$\HK\le(1+\sqrt{B_0})K$.

For $L(\delta_K)\ge B_0 K$ use Lemma~\ref{continuation} with $r=N$ and $U=T$. Then $K\le T$
and $\HK=K+T/h_0$. This proves \eqref{window} in both cases.
\end{proof}
\section{Full-aperture measurements}\label{sec:full}
Fix a compact family $\Ccal\subset\Ncal$ and $c\in\Ccal$. Until Section~\ref{sec:global}, the pair
$(c_1,c_2)$ varies near $(c,c)$ in $\Ccal^2$. We work with
$Y=\R_s\times\Sph\times\Sph$. Input cutoffs equal one near $X$ and are
supported in a slightly larger ball. For the compositions below we extend
\eqref{D} by integrating over $\R^3$ with this smooth input cutoff.
This agrees with \eqref{D} on inputs supported in $X$ and introduces no
boundary singularities. All microlocal statements concern
nonzero covectors. In particular, a statement over $X$ includes base points
on $\partial X$.

\subsection{Fourier integral representation}\label{sec:two}
For $b\in d^\perp$ write $\Gamma_c(t;d,b)$ for the unique ray equal to
$td+b$ in the remote past. This fixes the time origin by the incident plane. At $x=\Gamma_{c_j}(t_j;d_j,b_j)$ put
\[
 p_j=g_{c_j}\dot\Gamma_{c_j}(t_j;d_j,b_j),\qquad
 |p_j|=c_j(x)^{-1}.
\]
We identify $T_d^*\Sph$ with $d^\perp$ by the Euclidean metric. The two
angular covectors retain the offsets of the incident lines separately,
as in the source and receiver geometry of \cite{SdH}.

\begin{lemma}[Two-wave kernel]\label{lem:fio}
On bounded time windows and conic patches where $\tau\ne0$ and
$p_1+p_2\ne0$, the kernel of $\Obs_{12}$ is locally a sum of elliptic
Fourier integral distributions of operator order $-1/2$, modulo a smooth
kernel. The parametrized canonical relation in $T^*Y\times T^*\R^3$ is
\begin{equation}\label{rel}
\begin{aligned}
 \mathfrak C_{12}=\big\{&(s,d_1,d_2;\tau,\eta_1,\eta_2;x,\xi):\\
 &x=\Gamma_{c_j}(t_j;d_j,b_j),\quad b_j\in d_j^\perp,\quad j=1,2,\\
 &s=t_1+t_2,\quad \eta_j=-\tau b_j,\quad
 \xi=\tau(p_1+p_2)\big\}.
\end{aligned}
\end{equation}
Different lifts with the same image are counted separately. The sign of
$\tau$ corresponds to the oscillatory phase $+i\tau s$, so $\tau=-k$ in
the time transform of Section~\ref{sec:pre}.
\end{lemma}

\begin{proof}
\emph{Step 1. Propagation of a plane impulse.}
For one speed, the free phase and its differential along $x=td+b$ satisfy
\[
 \psi=\tau(t-x\cdot d),\qquad
 (\partial_t\psi,\partial_x\psi,d_d\psi)
 =(\tau,-\tau d,-\tau(I-d\otimes d)x)=(\tau,-\tau d,-\tau b).
\]
Choose the characteristic branch of $|\zeta|^2-n(x)\tau^2=0$ with
$\zeta=-\tau p$. Dividing Hamilton's equations by
$dt/d\lambda=-2n\tau$ gives
\begin{equation}\label{flow}
 \dot x=c^2p,\qquad
 \dot p=\frac{\nabla n}{2n}=-\frac{\nabla c}{c},\qquad
 \dot\tau=0,\qquad \dot\eta=0.
\end{equation}
Indeed the principal symbol is independent of $t,d,\eta$. The initial
plane pulse fixes this branch for both signs of $\tau$. The transported
covectors are therefore $(\tau,-\tau p,-\tau b)$.

The map $(t,d,b)\mapsto(x,p)$ has a smooth local inverse on the unit
cosphere. Flow back for a fixed time $T$ to the free incoming region,
possible locally by Assumption~\ref{as:nt}. If the resulting point and
momentum are $(z,d)$, then
\[
 z=(t-T)d+b,\qquad t=T+z\cdot d,\qquad b=z-(z\cdot d)d.
\]
In particular the critical manifold for the incident wave projects
submersively to $x$.

The finite-time wave parametrix and the local phase representation
\cite[Chapter XXV]{H} give, on each branch, modulo smooth terms,
\begin{equation}\label{pulseFIO}
 U_j(t,x,d_j)=
 \int e^{i\tau(t-\varphi_j(x,d_j,\vartheta_j))}
 a_j(t,x,d_j,\tau,\vartheta_j)\,\dd\vartheta_j\,\dd\tau ,
 \qquad \vartheta_j\in\R^{h_j}.
\end{equation}
Here $\tau$ serves as homogeneous scale. In scaled variables $a_j$ has
order $h_j/2$ in $\tau$. The initial impulse has amplitude of order zero
and each extra scaled phase variable contributes $1/2$ by stationary phase.
Transport preserves its nonzero leading coefficient. On
$\partial_{\vartheta_j}\varphi_j=0$ the time and covector identities give
\begin{equation}\label{crit}
 t_j=\varphi_j,\qquad \partial_x\varphi_j=p_j,\qquad
 d_{d_j}\varphi_j=b_j .
\end{equation}
The auxiliary variables allow the base projection of the front to have caustics.

\emph{Step 2. Time convolution.}
The support bound in \eqref{D} permits compact cutoffs on the individual
times on each bounded $s$ window. A smooth factor gives a smooth term
by time convolution since the singular covectors have nonzero time component.
For two terms of \eqref{pulseFIO} the kernel before applying $\partial_s$ is
\[
 \int e^{i[\lambda(t-\varphi_1)+\tau(s-t-\varphi_2)]}
 a_1(t,x,d_1,\lambda,\vartheta_1)a_2(s-t,x,d_2,\tau,\vartheta_2)
 \,\dd t\,\dd\lambda\,\dd\tau\,\dd\vartheta_1\,\dd\vartheta_2 .
\]
Off a cone about $\lambda=\tau$, integration by parts in $t$ gains
$|\lambda-\tau|^{-1}$ at each step. On the cone put $\mu=\lambda/\tau$.
For $\Psi=\mu(t-\varphi_1)+s-t-\varphi_2$,
\[
 \nabla_{t,\mu}\Psi=\binom{\mu-1}{t-\varphi_1},\qquad
 \nabla^2_{t,\mu}\Psi=\begin{pmatrix}0&1\\1&0\end{pmatrix},
 \quad \det\nabla^2_{t,\mu}\Psi=-1 .
\]
The stationary point is $(\varphi_1,1)$. The factor $2\pi/|\tau|$
cancels the scale in $\dd\lambda=|\tau|\dd\mu$. Applying $\partial_s$
multiplies the leading term by $i\tau$. Thus the reduced phase and
scaled amplitude order are
\[
 \Phi=\tau(s-\varphi_1-\varphi_2),\qquad
 1+(h_1+h_2)/2 .
\]

\emph{Step 3. Nondegeneracy and order.}
Let $E_j=\partial_{\vartheta_j}\varphi_j$ and $h=h_1+h_2$.
Nondegeneracy of the individual phases gives $\operatorname{rank}dE_j=h_j$.
The submersion in Step 1 implies that $d_xE_j\,u$ lies in the range
of $d_{d_j,\vartheta_j}E_j$ for every $u$, by lifting $u$ to a vector
tangent to $E_j=0$. Hence the latter map has rank $h_j$. The joint
critical equations therefore satisfy
\[
 \frac{\partial(s-\varphi_1-\varphi_2,E_1,E_2)}
      {\partial(s,(d_1,\vartheta_1),(d_2,\vartheta_2))}
 =
 \begin{pmatrix}
 1& * & *\\
 0&d_{d_1,\vartheta_1}E_1&0\\
 0&0&d_{d_2,\vartheta_2}E_2
 \end{pmatrix},
 \qquad \operatorname{rank}=1+h .
\]
In the homogeneous variables $(\tau,\tau\vartheta_1,\tau\vartheta_2)$
the Jacobian contributes $|\tau|^{-h}$. Thus
\[
 \operatorname{ord}(\Obs_{12})
 =\underbrace{1+h/2-h}_{\text{amplitude}}
  +\frac{1+h}{2}-\frac{\dim Y+3}{4}=-\frac12 .
\]

\emph{Step 4. Canonical relation.}
On the critical set the derivatives in the base variables satisfy
\[
 \partial_s\Phi=\tau,\qquad
 d_{d_j}\Phi=-\tau d_{d_j}\varphi_j=-\tau b_j,\qquad
 -\partial_x\Phi=\tau(\partial_x\varphi_1+\partial_x\varphi_2)=\tau(p_1+p_2).
\]
The equation $s=\varphi_1+\varphi_2$ and \eqref{crit} give \eqref{rel}.
\end{proof}

\subsection{Localization of principal and returning branches}
Let $\pi_Y$ and $\pi_X$ be the projections of \eqref{rel} to data and
object covectors, respectively. A lift of a data covector specifies
the two ray times and their common point. Use the reference norm
$|\xi|_0=c(x)|\xi|$ at the base point of each covector.

\begin{lemma}[Frequency gap at a return]\label{lem:gap}
At $(c,c)$ fix $x\in X$, $\xi\ne0$ and select the same incoming ray twice, with
\[
 p_1=p_2=\xi/|\xi|_0,\qquad
 t_1=t_2=t,\qquad \tau=|\xi|_0/2 .
\]
The selected lift has $|\xi|_0/(2|\tau|)=1$. There are only finitely many
other lifts over $X$. At all such lifts, uniformly in the choice of
$(x,\xi)$, there are constants $0<\rho_-\le\rho_+<1$ such that
\begin{equation}\label{gap}
 \rho_-\le \frac{|\xi_{\rm ret}|_0}{2|\tau|}\le\rho_+ .
\end{equation}
\end{lemma}
\begin{proof}
\emph{Time shifts.} The data determine $d_j,b_j=-\eta_j/\tau$ and $s=2t$.
Both incoming lines coincide. Write $\Gamma(t)=\Gamma_c(t;d,b)$.
Any other lift corresponds to a root
\begin{equation}\label{loop}
 u\ne0,\qquad \Gamma(t+u)=\Gamma(t-u)=y\in X,\qquad
 \xi_{\rm ret}=\tau\big(p(t+u)+p(t-u)\big).
\end{equation}

\emph{Exclusion of parallel velocities.}
Put $V_\pm=\dot\Gamma(t\pm u)$. If $V_+=V_-$, the two states in
\eqref{loop} agree, giving a periodic orbit of period $2|u|$. If $V_+=-V_-$,
the curves $r\mapsto\Gamma(t+u+r)$ and $r\mapsto\Gamma(t-u-r)$ have the same
initial data. Differentiating their equality at $r=-u$ gives
$2\dot\Gamma(t)=0$. The first alternative contradicts nontrapping and the
second contradicts unit speed. In particular,
\[
 \partial_u\big[\Gamma(t+u)-\Gamma(t-u)\big]=V_++V_-\ne0 .
\]

\emph{Bounds and compactness.}
All geodesics starting in $X$ have escaped $X$ for $|u|\ge T_c$
with a common $T_c$. Indeed outward exit beyond a larger ball persists
on an open set of initial states, and finitely many such sets cover
$X\times\Sph$. Uniformly for $v\in\Sph$,
\[
 \gamma_c(u;x,v)-\gamma_c(-u;x,v)=2uc(x)v+O(u^2).
\]
Consequently every return has $u_0\le |u|\le T_c$ for some $u_0>0$.
The nonzero derivative above makes the roots isolated for each initial
state, hence finite. The set of all returning triples $(x,v,u)$ is closed
in this compact range. With $\alpha$ the angle between the two momenta
at $y$ in the dual metric,
\[
 \frac{|\xi_{\rm ret}|_0^2}{4|\tau|^2}
 =\tfrac14\big(1+1+2\cos\alpha\big)=\cos^2(\alpha/2).
\]
This continuous expression lies strictly between zero and one on the
return set. Its extrema give \eqref{gap}. If the set is empty, any
$0<\rho_-<\rho_+<1$ will do.
\end{proof}

\begin{lemma}[Separation of lifts]\label{lem:patch}
Near $(c,c)$ there are finitely many fixed windows $\chi_\ell$ and
order-zero Fourier multipliers $\Pi_\ell(D_y)$ in local coordinates
$y=(s,d_1,d_2)$ such that, on inputs supported in $X$,
\begin{equation}\label{patch}
 \mathcal F_\ell:=\Pi_\ell(D_y)\chi_\ell\Obs_{12}
 =\mathcal P_\ell+\sum_{j=1}^{J_\ell}\mathcal B_{\ell,j}+\mathcal R_\ell .
\end{equation}
Here $\mathcal R_\ell$ is smoothing. The other summands are individual
order $-1/2$ branches with embedded data projection and submersive object
projection. The principal symbols of the $\mathcal P_\ell$ are nonzero
on patches projecting onto a cover of all nonzero covectors over $X$.
There are constants $0<\rho_0<\rho_{\rm r}<\rho_{\rm p}<1$ such that
\begin{equation}\label{ratio}
 \frac{|\xi|_0}{2|\tau|}\ge \rho_{\rm p}\ \text{on }\mathcal P_\ell,\qquad
 \rho_0\le\frac{|\xi|_0}{2|\tau|}\le \rho_{\rm r}\ \text{on }\mathcal B_{\ell,j}.
\end{equation}
All of these branches lie in cones $|\tau|\gtrsim|(\tau,\eta_1,\eta_2)|$.
\end{lemma}
\begin{proof}
\emph{Step 1. Dimension and data projection.}
By \eqref{flow} and the incoming parametrization the relation has local
coordinates $(x,p_1,p_2,\tau)$, $|p_j|=c_j(x)^{-1}$. Its dimension is
$3+2+2+1=8$. At a reference lift, take a tangent vector in $\ker d\pi_Y$.
Differentiating \eqref{rel} gives
\[
 \delta\tau=0,\quad \delta d_j=0,\quad
 0=\delta\eta_j=-\tau\delta b_j,\quad
 \delta t_1+\delta t_2=0.
\]
With $\delta t_1=h=-\delta t_2$ the common point satisfies
\[
 \delta x=h\dot\Gamma_1=-h\dot\Gamma_2
 \quad\Longrightarrow\quad h(\dot\Gamma_1+\dot\Gamma_2)=0 .
\]
The sum is nonzero by Lemma~\ref{lem:gap} at a return and by unit speed
at the principal lift. Hence $h=0$, all ray parameters are fixed, and
$\ker d\pi_Y=0$.

\emph{Step 2. Object projection.}
Since $x$ is free it suffices to span the vertical space at fixed $x$.
The vertical differential has range
\[
 \big\{\tau(\delta p_1+\delta p_2)+(p_1+p_2)\delta\tau:
        \delta p_j\in p_j^\perp,\ \delta\tau\in\R\big\}.
\]
If $p_1,p_2$ are independent, $(p_1^\perp+p_2^\perp)^\perp
=\operatorname{span}(p_1)\cap\operatorname{span}(p_2)=\{0\}$.
If they coincide, $p_1^\perp+\operatorname{span}(2p_1)=\R^3$.
Thus $\operatorname{rank}d\pi_X=6$ and the fibers have dimension two.

\emph{Step 3. Uniform patches.}
Fix a reference data direction, normalizing $|\tau|=1$. Choose
\[
 0<\rho_0<\rho_-\le\rho_+<\rho_{\rm r}<\rho_{\rm p}<1 .
\]
Around its finitely many lifts take disjoint neighborhoods in the
parameter space of \eqref{rel}. On each, eight components of $\pi_Y$
have an invertible differential and a six-dimensional minor of $\pi_X$
is nonzero. Shrinking to coordinate balls, if $B$ is the central
eight-by-eight differential and $h$ denotes the selected components, then
\[
 \|B^{-1}dh-I\|_{\rm op}\le\tfrac12,\qquad
 |B^{-1}(h(z_1)-h(z_2))|\ge\tfrac12|z_1-z_2|.
\]
Here $\|\cdot\|_{\rm op}$ is the Euclidean operator norm on $\R^8$.
The second inequality follows by integration along the coordinate segment.
Both rank conditions, injectivity and \eqref{ratio} persist for nearby
pairs by smooth dependence of finite-time flows.

No additional lift enters a sufficiently small data patch with spatial
support slightly enlarged. Otherwise a sequence approaching the reference
data and speeds with supports decreasing to $X$ would have an extra lift
outside the chosen neighborhoods. The offsets $b_j$ are bounded by the
data, and on a ball of radius $R'>R$ the incoming times satisfy
$-R'\le t_j\le s+R'$. A converging subsequence would give an omitted
reference lift, a contradiction.

\emph{Step 4. Cutoffs.}
Choose a base window $\chi_\ell$ and a conic frequency cutoff $\Pi_\ell$
whose joint support at high frequency lies in this patch and whose product
is nonzero at the selected data direction. Smooth the symbol at the origin.
Split the oscillatory integrals by a partition in the ray parameters
before projecting to the data side. Off the critical set integration by
parts gives $\mathcal R_\ell$. Only the sum in \eqref{patch} is measured.
Submersivity of $\pi_X$ gives an open object patch where the principal
amplitude is nonzero. A finite subcover of the unit cosphere over $X$
and a common shrinking of the speed neighborhood prove the lemma.
\end{proof}

In each chart $D_y=-i\partial_y$ and $\Pi_\ell(D_y)$ denotes multiplication
by the cutoff $\Pi_\ell$ on the Fourier side. We extend the windowed data
by zero outside the angular chart. The angular coordinates
are independent of $s$, and the chart densities are bounded above and below
on the window supports. The operators in \eqref{patch} use Lebesgue measure
in the resulting $\R^5$ coordinates.

\subsection{Normal operators and a negative Sobolev estimate}
Let $\Lambda_s=(1+4D_s^2)^{1/2}$, where $D_s=-i\partial_s$.
The factor $4$ normalizes the principal temporal frequency to $2|\tau|$.

\begin{lemma}[Normal operator of one branch]\label{lem:normal}
Let $G$ denote one of $\mathcal P_\ell,\mathcal B_{\ell,j}$ and let $C_G$
be its parametrized canonical relation. For every integer $m\ge0$,
\begin{align}
 G^*\Lambda_s^{-2m}G&\in\Psi^{-2m}(\R^3),\label{normalorder}\\
 \sigma_{-2m}(G^*\Lambda_s^{-2m}G)(x,\xi)
 &=\int_{C_G\cap\pi_X^{-1}(x,\xi)}
       (2|\tau|)^{-2m}|\sigma(G)|^2\dd\mu_G .\label{normalsymbol}
\end{align}
The fiber density $d\mu_G$ is positive and independent of $m$ in fixed
half-density coordinates. For integers $j\ge0$,
\begin{align}
 \|\partial_s^j\mathcal F_\ell f\|_{L^2(\R^5)}
 &\le C_j\|f\|_{H^j(\R^3)},\quad f\in H^j_X,\label{regular}\\
 \|\Lambda_s^{-m}\mathcal F_\ell f\|_{L^2(\R^5)}
 &\le C_m\|f\|_{H^{-m}(\R^3)},\quad f\in H^{-m}_X.\label{bounded}
\end{align}
\end{lemma}
\begin{proof}
On the cone of Lemma~\ref{lem:patch} the temporal multiplier extends, by
a slightly larger conic cutoff, to a classical joint symbol of order $-2m$.
Its principal part is $(2|\tau|)^{-2m}$. Use compact spatial and data
cutoffs in the composition. The Fourier multiplier kernel off the base
diagonal is smooth and rapidly decreasing at infinity, hence the tails
discarded in localizing the composition contribute smoothing terms.

\emph{Clean composition.} The matching set and its linearized equations are
\begin{align*}
 C_G\times_{T^*Y}C_G
 &=\{(z,z'):\pi_Y z=\pi_Y z'\}=\{(z,z):z\in C_G\},\\
 d\pi_Y(z)u=d\pi_Y(z)u'
 &\quad\Longleftrightarrow\quad u=u'.
\end{align*}
Thus the tangent space is exactly the space of matched tangent vectors.
Projection onto the exterior variables sends $(z,z)$ to
$(\pi_X z,\pi_X z)$. By Lemma~\ref{lem:patch} this is a submersion
onto an open part of the diagonal. The excess and order are
\[
 e=8-(8+8-10)=8-6=2,\qquad
 -\tfrac12-2m-\tfrac12+e/2=-2m .
\]
The clean composition formula \cite[Chapter XXV]{H} gives
\eqref{normalorder}--\eqref{normalsymbol}, since the adjoint contributes
the conjugate symbol on the same lift.

\emph{Norm bounds.} Replacing the middle factor by $D_s^{2j}$ gives an
operator of order $2j$. For smooth compactly supported $f$,
\begin{align*}
 \|\partial_s^j Gf\|_{L^2(\R^5)}^2
 &=\langle G^*D_s^{2j}G f,f\rangle
 \le \|G^*D_s^{2j}G f\|_{H^{-j}(\R^3)}\|f\|_{H^j(\R^3)}
 \le C_j\|f\|_{H^j(\R^3)}^2,\\
 \|\Lambda_s^{-m}Gf\|_{L^2(\R^5)}^2
 &\le \|G^*\Lambda_s^{-2m}G f\|_{H^m(\R^3)}\|f\|_{H^{-m}(\R^3)}
 \le C_m\|f\|_{H^{-m}(\R^3)}^2 .
\end{align*}
Sum the branch norms in \eqref{patch}, include the smoothing term and
approximate by mollification in the slightly enlarged ball.

\emph{Uniformity.} Use the compact family of speed pairs restricted to
a closed neighborhood inside the patch construction. The finite-time
flows and transport equations have uniform derivative bounds of each
fixed order. Truncating the wave parametrix at sufficiently high order
and applying energy estimates to the remainder gives any prescribed
finite kernel bound. The nonzero minors of Lemma~\ref{lem:patch} stay
bounded away from zero on the smaller patches. Clean stationary phase
therefore bounds the required symbol seminorms uniformly for each fixed
$m,j$. These estimates concern individual branches and do not assume
that different branches intersect cleanly.
\end{proof}

\begin{lemma}[Absorption of returning branches]\label{lem:weak}
For all sufficiently large integers $m$, uniformly near $(c,c)$,
\begin{equation}\label{compact}
 \|f\|_{H^{-m}(\R^3)}
 \le C_m\left(\sum_\ell\|\Lambda_s^{-m}\mathcal F_\ell f\|_{L^2(\R^5)}
             +\|f\|_{H^{-m-1/2}(\R^3)}\right),\qquad f\in H^{-m}_X .
\end{equation}
\end{lemma}
\begin{proof}
\emph{Step 1. Comparison on the fibers.} Fix the cutoffs independently
of $m$. Set
\[
 N_{\rm p}(m)=\sum_\ell\mathcal P_\ell^*\Lambda_s^{-2m}\mathcal P_\ell,\qquad
 N_{\rm r}(m)=\sum_{\ell,j}\mathcal B_{\ell,j}^*\Lambda_s^{-2m}\mathcal B_{\ell,j}.
\]
At every unit reference covector a principal amplitude is nonzero on an
open part of its two-dimensional fiber. Formula \eqref{normalsymbol}
at $m=0$, compactness and continuity of the fiber integrals give
\[
 \sigma_0(N_{\rm p}(0))\ge c_*>0,\qquad
 0\le\sigma_0(N_{\rm r}(0))\le C_* .
\]
These bounds hold on a neighborhood of $X$ after shrinking the speed
neighborhood. The identity
\[
 (2|\tau|)^{-2m}=|\xi|_0^{-2m}
       \left(\frac{|\xi|_0}{2|\tau|}\right)^{2m}
\]
inside \eqref{normalsymbol} and the inequalities \eqref{ratio} yield
\begin{equation}\label{sigbounds}
 \sigma_{-2m}(N_{\rm p}(m))\ge c_*\rho_{\rm p}^{2m}|\xi|_0^{-2m},\qquad
 \sigma_{-2m}(N_{\rm r}(m))\le C_*\rho_{\rm r}^{2m}|\xi|_0^{-2m}.
\end{equation}
Only the unweighted fiber integrals enter $c_*,C_*$.

\emph{Step 2. Comparison of quadratic forms.}
Put $J=\max(1,\max_\ell J_\ell)$. For $u,v_j,r\in L^2(\R^5)$,
\begin{align*}
 \|u+\textstyle\sum_j v_j+r\|_{L^2(\R^5)}^2
 &\ge \tfrac12\|u\|_{L^2(\R^5)}^2-\|\textstyle\sum_j v_j+r\|_{L^2(\R^5)}^2\\
 &\ge \tfrac12\|u\|_{L^2(\R^5)}^2-2J\sum_j\|v_j\|_{L^2(\R^5)}^2
          -2\|r\|_{L^2(\R^5)}^2
\end{align*}
for at most $J$ terms. Apply this to the weighted summands in \eqref{patch}.
With $Q_m=\tfrac12N_{\rm p}(m)-2JN_{\rm r}(m)$ we get
\begin{equation}\label{form}
 \sum_\ell\|\Lambda_s^{-m}\mathcal F_\ell f\|_{L^2(\R^5)}^2
 \ge\langle Q_m f,f\rangle-C_m\|f\|_{H^{-m-1/2}(\R^3)}^2 .
\end{equation}
This avoids all mixed branch compositions.

\emph{Step 3. Choice of the order.}
Fix an integer $m_*$ with $2JC_*(\rho_{\rm r}/\rho_{\rm p})^{2m_*}<c_*/4$.
For every $m\ge m_*$, \eqref{sigbounds} gives
\[
 \sigma_{-2m}(Q_m)\ge
 \rho_{\rm p}^{2m}\big(c_*/2-2JC_*(\rho_{\rm r}/\rho_{\rm p})^{2m}\big)|\xi|_0^{-2m}
 \ge 2\lambda_m|\xi|^{-2m}
\]
for some $\lambda_m>0$, since $|\xi|_0=c(x)|\xi|$.
Let $\zeta=1$ near $X$ be supported where this holds.
The sharp G\aa rding inequality \cite{H} for
$\zeta[Q_m-\lambda_m(1-\Delta)^{-m}]\zeta$ implies
\[
 \langle Q_m f,f\rangle
 \ge\lambda_m\|f\|_{H^{-m}(\R^3)}^2-C_m\|f\|_{H^{-m-1/2}(\R^3)}^2.
\]
Indeed the principal symbol is nonnegative and the error has order
$-2m-1$. Inserting this into \eqref{form} proves \eqref{compact}.
We need no uniform control of lower-order terms as $m$ varies.
\end{proof}

\subsection{Spatial estimates without loss of derivatives}
The next two lemmas give \eqref{compact} for $m=0$. Their cutoffs may differ.

\begin{lemma}[Angular separation]\label{lem:angle}
If $c\in\Vcal$, one can choose finitely many fixed windows and multipliers
near $(c,c)$ for which \eqref{regular} and \eqref{compact} hold with $m=0$.
\end{lemma}
\begin{proof}
For $x\in X$, $\xi\ne0$ put $\nu=\xi/|\xi|$. Use Assumption~\ref{as:angle}
to choose $w$ in \eqref{angle}. At the reference pair take
\[
 p_1=\frac{v_+}{c(x)},\quad p_2=\frac{v_-}{c(x)},\quad
 \tau=\frac{c(x)|\xi|}{2\sqrt{1-|w|^2}} .
\]
Then
\[
 \tau(p_1+p_2)=\xi,\qquad
 \dot\Gamma_1+\dot\Gamma_2=2c(x)\sqrt{1-|w|^2}\,\nu\ne0 .
\]
Another lift would have times $(t_1+u,t_2-u)$ with $u\ne0$, and hence
\[
 \gamma_c(u;x,v_+)=\gamma_c(-u;x,v_-)\in X,
\]
contrary to \eqref{angle}. The differential tests of
Lemma~\ref{lem:patch} still apply. The two momenta are either independent
or equal, and the velocity sum is nonzero. The compactness argument in
Step 3 of that lemma excludes additional lifts over a slightly larger
support for nearby speeds. Taking a finite cover gives \eqref{patch}
with $J_\ell=0$. By \eqref{normalsymbol} the sum of principal normals
is elliptic of order zero. Equations \eqref{form} and the ensuing
G\aa rding estimate now apply at $m=0$ with $N_{\rm r}(0)=0$.
\end{proof}

\begin{lemma}[Ordering by a spatial weight]\label{lem:order}
If $c\in\Ocal$, one can choose fixed windows and multipliers near $(c,c)$
so that \eqref{regular} and \eqref{compact} hold with $m=0$.
\end{lemma}
\begin{proof}
Let $\phi$ be as in Assumption~\ref{as:order}. If there are no returns,
$w=0$ works in Lemma~\ref{lem:angle}. Otherwise the compact return set
of Lemma~\ref{lem:gap} gives
\[
 4\epsilon<\min_{x=\gamma(0),\ y=\gamma(t)=\gamma(-t)\in X,\ x\in X,\ t>0}
                   (\phi(y)-\phi(x))
\]
for some $\epsilon>0$. This use of an ordering function is motivated by
\cite[Lemmas 2.1 and 4.8]{QXXZ}. At a coincident lift over $x_\ell$ shrink
the patches of Lemma~\ref{lem:patch} before extracting the finite cover.
By continuity and the exclusion of distant lifts,
\[
 \phi(x)\le\phi(x_\ell)+\epsilon\quad\text{on }\mathcal P_\ell,\qquad
 \phi(x)\ge\phi(x_\ell)+3\epsilon\quad\text{on }\mathcal B_{\ell,j}.
\]
These comparisons use the reference function also for nearby speed pairs.

Choose $M>0$, extend $\phi$ smoothly after a spatial cutoff and put
\[
 v=e^{M\phi}f,\qquad
 \widetilde{\mathcal F}_\ell=e^{M\phi(x_\ell)}\mathcal F_\ell e^{-M\phi}.
\]
At an input point $x$ the squared symbol of each branch acquires
$e^{2M(\phi(x_\ell)-\phi(x))}$. Consequently the sums of individual
unweighted normals for these transformed branches satisfy
\[
 \sigma_0(\widetilde N_{\rm p})\ge c_* e^{-2M\epsilon},\qquad
 \sigma_0(\widetilde N_{\rm r})\le C_* e^{-6M\epsilon}.
\]
Take $2JC_*e^{-4M\epsilon}<c_*/4$. As in \eqref{form},
$\tfrac12\widetilde N_{\rm p}-2J\widetilde N_{\rm r}$ has symbol at least
$c_*e^{-2M\epsilon}/4$, so
\begin{align*}
 \|f\|_{L^2(\R^3)}
 &\le C_M\|v\|_{L^2(\R^3)}\\
 &\le C_M\left(\sum_\ell e^{M\phi(x_\ell)}
        \|\mathcal F_\ell f\|_{L^2(\R^5)}
            +\|e^{M\phi}f\|_{H^{-1/2}(\R^3)}\right).
\end{align*}
Multiplication by the fixed smooth weight is bounded on $H^{-1/2}(\R^3)$.
This proves \eqref{compact} with $m=0$, while \eqref{regular} follows from
Lemma~\ref{lem:normal}.
\end{proof}

\subsection{Fixed-frequency uniqueness and the compact error}
For $f\in H^{-m}_X$ extend $\Tr_{12}$ by bilinear duality,
\[
 \Tr_{12}f(k,d_1,d_2)=\langle f,\zeta u_1u_2\rangle,\qquad
 \zeta\in C_c^\infty(\R^3),\quad \zeta=1\text{ near } X.
\]
Smoothness of $u_j$ and the support of $f$ make this independent of $\zeta$.

\begin{lemma}[Completeness for distributions]\label{lem:inj}
For smooth positive speeds with the prescribed exterior value and
any integer $m\ge0$,
\[
 f\in H^{-m}_X,\qquad \Tr_{12}f(1,d_1,d_2)=0
 \ \text{for all }d_1,d_2\in\Sph
 \quad\Longrightarrow\quad f=0.
\]
\end{lemma}
\begin{proof}
\emph{Step 1. Products of local solutions.}
Take concentric balls $X\Subset B'\Subset B$ and local solutions
$(\Delta+n_j)v_j=0$ near $\overline B$. At $k=1$ put
\[
 h_j=v_j-R_0(1)(V_j v_j),\qquad
 (\Delta+1)h_j=-V_jv_j+V_jv_j=0\quad\text{in }B .
\]
The regular spherical Bessel expansion of $h_j$ converges in $L^2(B)$.
Each finite sum is a superposition of plane waves by the plane wave
expansion. If $h_{j,n}$ denotes such a sum, then
\[
 v_{j,n}=(I-R_0(1)V_j)^{-1}h_{j,n},\qquad
 \|v_{j,n}-v_j\|_{L^2(B)}\le C_j\|h_{j,n}-h_j\|_{L^2(B)}\longrightarrow0 .
\]
The inverse exists by Section~\ref{sec:pre}. Each $v_{j,n}$ is the
corresponding superposition of total fields. Choose an integer $h>m+3/2$.
Interior estimates for the homogeneous difference equations give
\[
 \|v_{j,n}-v_j\|_{H^h(B')}\le C_{j,h}\|v_{j,n}-v_j\|_{L^2(B)}.
\]
Since $H^h(B')$ is an algebra, for $\zeta$ supported in $B'$,
$\zeta v_{1,n}v_{2,n}\to\zeta v_1v_2$ in $H^m(\R^3)$. The hypothesis,
linearity and continuity of the bilinear pairing imply
$\langle f,\zeta v_1v_2\rangle=0$.

\emph{Step 2. Complex geometric optics solutions.}
Fix $\xi\in\R^3$ and orthonormal $e_1,e_2\perp\xi$. For $t$ large take
\[
 \rho_{1,2}=\tfrac12\xi\pm
 \left(\sqrt{1+t^2-|\xi|^2/4}\,e_1+it e_2\right).
\]
Thus $\rho_j\cdot\rho_j=1$ and $\rho_1+\rho_2=\xi$. The ansatz
$v_j=e^{i\rho_j\cdot x}(1+r_j)$ reduces the equation to
\[
 (\Delta+2i\rho_j\cdot\nabla)r_j=-V_j(1+r_j).
\]
On a cube $Q$ of side $2D$ containing $\overline B$ in its interior,
in a frame containing $e_1,e_2$, use frequencies
$\nu=(\pi/D)(p+e_2/2)$ with integer coordinates $p\in\mathbb Z^3$ in
that frame. Denote by $H^h_{\rm a}(Q)$ the shifted Fourier space with norm
\[
 \|u\|_{H^h_{\rm a}(Q)}^2
 =\sum_\nu(1+|\nu|^2)^h|u_\nu|^2,\qquad
 u_\nu=|Q|^{-1/2}\int_Q u(x)e^{-i\nu\cdot x}\dd x .
\]
This basis is antiperiodic along $e_2$ and periodic along the other axes.
For $\rho=\rho_j$ the inverse multiplier $G_\rho$ satisfies
\begin{align*}
 (G_\rho u)_\nu&=-u_\nu/(|\nu|^2+2\rho\cdot\nu),\\
 \big||\nu|^2+2\rho\cdot\nu\big|&\ge2t|\nu\cdot e_2|\ge\pi t/D,\\
 \|G_\rho u\|_{H^h_{\rm a}(Q)}
 &\le D(\pi t)^{-1}\|u\|_{H^h_{\rm a}(Q)} .
\end{align*}
Because $V_j$ is smooth and vanishes near the faces, it belongs to
$H^h_{\rm a}(Q)$ and multiplication by $V_j$ is bounded there. For large
$t$ the map $r\mapsto-G_{\rho_j}(V_j+V_jr)$ has contraction constant
at most $1/2$. Its fixed point satisfies
\[
 \|r_j\|_{H^h_{\rm a}(Q)}\le \frac{2D}{\pi t}\|V_j\|_{H^h_{\rm a}(Q)} .
\]
On $B'$ the product of the exponentials is $e^{i\xi\cdot x}$, so
\[
 \|\zeta(v_1v_2-e^{i\xi\cdot x})\|_{H^m(\R^3)}
 \le C_{\xi,\zeta}\|r_1+r_2+r_1r_2\|_{H^h(B')}=O(t^{-1}).
\]
Step 1 and duality give $\langle f,\zeta e^{i\xi\cdot x}\rangle=0$
for all $\xi$. Fourier uniqueness proves the claim.
\end{proof}

\begin{lemma}[Removal of the compact error]\label{lem:remove}
Let $I_*=[1/2,3/2]$. Whenever \eqref{compact} holds locally with fixed
$m\ge0$, on a smaller neighborhood in $\Ccal^2$ we have
\begin{equation}\label{full}
 \|f\|_{H^{-m}(\R^3)}
 \le C\left(\sum_\ell\|\Lambda_s^{-m}\mathcal F_\ell f\|_{L^2(\R^5)}
       +\|\Tr_{12}f\|_{L^2(I_*\times\Sph\times\Sph)}\right).
\end{equation}
\end{lemma}
\begin{proof}
Suppose the estimate fails on a smaller closed neighborhood. Extract
a convergent sequence of pairs in this compact set, and write superscripts
$(i)$ for their operators and $(*)$ for the limiting pair. There are $f_i$
in $H^{-m}_X$ with
\[
 \|f_i\|_{H^{-m}(\R^3)}=1,\quad
 \sum_\ell\|\Lambda_s^{-m}\mathcal F_\ell^{(i)}f_i\|_{L^2(\R^5)}
 +\|\Tr_{12}^{(i)} f_i\|_{L^2(I_*\times\Sph\times\Sph)}\longrightarrow0 .
\]
By weak compactness and the compact Sobolev embedding for common compact
support, a subsequence satisfies
\[
 f_i\rightharpoonup f\text{ in }H^{-m}(\R^3),\qquad
 f_i\to f\text{ in }H^{-m-1/2}(\R^3),\qquad \supp f\subset X .
\]
The volume equation, continuity of inversion on the compact real band
and interior regularity give, with $u_j^{(i)}$ evaluated at the corresponding
directions and wavenumber,
\[
 \sup_{I_*\times\Sph\times\Sph}
 \|\zeta(u_1^{(i)}u_2^{(i)}-u_1^{(*)}u_2^{(*)})\|_{H^m(\R^3)}
 \longrightarrow0.
\]
Thus $\Tr_{12}^{(i)}f_i\to\Tr_{12}^{(*)}f$ pointwise there. Fatou's lemma
gives zero $L^2(I_*\times\Sph\times\Sph)$ norm for the limit. Continuity
gives vanishing at $k=1$ for every angle pair. Lemma~\ref{lem:inj} implies
$f=0$. Now \eqref{compact} applied to $f_i$ gives $1\le o(1)$, a contradiction.
\end{proof}

\subsection{Proofs of the full-aperture estimates}\label{sec:global}
\begin{proof}[Proof of the estimates in Theorems~\ref{th:nt} and~\ref{thm:full}]
\emph{Step 1. Data on the fixed band.}
Take $m$ from Lemma~\ref{lem:weak} in the nontrapping case. For the
second theorem take $m=0$ using Lemma~\ref{lem:angle} or~\ref{lem:order}.
Since $I_*\subset(0,K)$, \eqref{exact} gives
\[
 \|\Tr_{12}q\|_{L^2(I_*\times\Sph\times\Sph)}^2
 \le (4\pi)^2\sup_{k\in I_*}\frac{1+k^2}{k^4}\,e_K^2 .
\]

\emph{Step 2. Time-frequency splitting.}
With $\Obs=\Obs_{12}q$ as in Section~\ref{sec:cont}, the multipliers $\Lambda_s^{-m},\Pi_\ell(D_y),S_U$
commute in each fixed chart. Since $|\psi|\le1$ and
$1-\psi(k/U)=0$ for $|k|\le U/2$, for every positive integer $N$,
\begin{align*}
 \|\Lambda_s^{-m}\mathcal F_\ell q\|_{L^2(\R^5)}
 &\le C\|S_U(\chi_\ell\Obs)\|_{L^2(Y)}
       +\|(1-S_U)\mathcal F_\ell q\|_{L^2(\R^5)}\\
 &\le C\|S_U(\chi_\ell\Obs)\|_{L^2(Y)}
       +(2/U)^N\|\partial_s^N\mathcal F_\ell q\|_{L^2(\R^5)}\\
 &\le C\|S_U(\chi_\ell\Obs)\|_{L^2(Y)}+
              C_N U^{-N}\|q\|_{H^N(\R^3)} .
\end{align*}
The last step uses \eqref{regular}. The time cutoff remains inside $S_U$.
Compactness bounds the last spatial norm. Lemma~\ref{lem:remove} gives
\[
 \|q\|_{H^{-m}(\R^3)}\le
 C\left(e_K+\sum_\ell\|S_U(\chi_\ell\Obs)\|_{L^2(Y)}\right)+C_N U^{-N}.
\]

\emph{Step 3. Absorption and uniformity.}
Use Proposition~\ref{reduction} with $C\eta_0<1/2$ and $\delta_K\ge e_K$.
For its choice of $U$ this gives
\[
 (1-C\eta_0)\|q\|_{H^{-m}(\R^3)}
 \le C_{\eta_0,N,m}\big(\delta_K+\HK(K,\delta_K)^{-N}\big).
\]
Let $\delta_K$ decrease to $e_K$, including when $e_K=0$.
Cover the diagonal of $\Ccal^2$ by finitely many such neighborhoods.
For Theorem~\ref{th:nt} first choose $m$ above all their thresholds,
then apply Lemma~\ref{lem:remove} with this same $m$. On the compact
complement, if nonempty, $e_2$ is continuous and has positive minimum. Indeed,
$e_2=0$ would imply $\Tr_{12}q(1,d_1,d_2)=0$ for all directions and hence
$q=0$ by Lemma~\ref{lem:inj}. Thus on this complement
$\|q\|_{L^2(\R^3)}\le C e_2\le C e_K$ by the prior bound.
This proves \eqref{weak} and its $m=0$ version in the second theorem.
Every positive real exponent is covered by rounding up to an integer.

\emph{Step 4. Interpolation.}
For $m>0$, choose $M=m\theta/(1-\theta)$ and $N\ge r/\theta$.
Since $-m\theta+M(1-\theta)=0$,
\[
 \|q\|_{L^2(\R^3)}
 \le \|q\|_{H^{-m}(\R^3)}^\theta\|q\|_{H^M(\R^3)}^{1-\theta}
 \le C_{\theta,r}\big(e_K^\theta+\HK(K,e_K)^{-r}\big).
\]
For $m=0$ take $N=r$ directly. In both cases
\begin{equation}\label{compare}
 c_1-c_2=-\frac{c_1^2c_2^2}{c_1+c_2}\,q
\end{equation}
has uniformly bounded multiplier. This proves \eqref{strong} and
\eqref{est}. Appendix~\ref{app:dense} proves the topological assertion.
\end{proof}

\section{Backscattering measurements}\label{sec:back}
\subsection{Progressive wave expansion}
Take $d_1=d_2=d$ throughout this section and write $\Obs$ for the signal
constructed from $q$ in this experiment. We now have only one angular
covector, so the localization in Section~\ref{sec:full} is unavailable.
The smallness hypothesis of Theorem~\ref{thm:back} allows us to control
the whole leading pulse by a perturbation of the Euclidean Radon transform.
The argument uses only the indicated finite number of derivatives.

Apply Lemma 3.2 and Proposition 3.1 of \cite{SU} with the larger radius
$\rho=4R$ and $m=9$. This radius leaves room for nested time windows. For $x\in B_R$ and $|t|< 11R$ their expansion gives
\begin{equation}\label{GO}
 U_j=\alpha_j(x,d)\delta(t-\phi_j(x,d))+
 \beta_j(x,d)H(t-\phi_j(x,d))+r_j(t,x,d),
\end{equation}
where, uniformly in the indicated variables,
\begin{align*}
 \|\phi_j-x\cdot d\|_{C^9(B_{2R}\times\Sph)}+\|\alpha_j-1\|_{C^7(B_{2R}\times\Sph)}
 &\le C\eps,\qquad \|\beta_j\|_{L^\infty(B_R\times\Sph)}\le C\eps,\\
 \|r_j(t,\cdot,d)\|_{L^\infty(B_R)}
 +\|\partial_t r_j(t,\cdot,d)\|_{L^2(B_R)}&\le C\eps .
\end{align*}
The time bound in that proposition is $3T$ with
$T=\rho+O(\eps)$, so the stated interval is available for small $\eps$.
We can require $|\phi_j|\le5R/4$ on $B_R$. There $r_j$ vanishes for $t<-2R$
in this interval, by \eqref{GO} and the support of $U_j$.

\subsection{Reduction to a generalized Radon transform}
Put $I=[-3R,3R]$, $J=(-5R,5R)$ and
\[
 \Phi=\phi_1+\phi_2,\qquad a=\alpha_1\alpha_2,\qquad
 M(s,d)=\partial_s\int q(x)a(x,d)\delta(s-\Phi(x,d))\dd x.
\]
The product in $a$ follows from the convolution of the leading pulses
in \eqref{GO}, as on the left side of (4.2) of \cite{SU}.
Thus $\supp_s M\subset[-5R/2,5R/2]\subset I$.

\begin{lemma}\label{local}
On $J\times\Sph$ one has $\Obs=M+E$ with
$\|E\|_{L^2(J\times\Sph)}\le C\eps\|q\|_{L^2(\R^3)}$.
\end{lemma}
\begin{proof}
When $s\in J$, both times in any nonzero convolution term are at least
$-2R$ and at most $7R$. One may multiply each term of \eqref{GO} by a smooth
time cutoff equal to one on $[-2R,8R]$ before convolving. Its upper
transition produces no term on $J$. Write $F_j=\beta_j H(t-\phi_j)+r_j$.
After removing $M$, the terms arising from a single $F_j$ are the integrals
against $q$ of
\[
 (\alpha_1\beta_2+\alpha_2\beta_1)\delta(s-\Phi),\qquad
 \alpha_1\partial_t r_2(s-\phi_1)+\alpha_2\partial_t r_1(s-\phi_2).
\]
For the first term $d\cdot\nabla_x\Phi\ge1$ on $B_R$. Along each line
$x=y+td$, $y\in d^\perp$, change variables from $t$ to $\Phi(y+td,d)$.
Cauchy--Schwarz over the projected disk of area $\pi R^2$ gives, for any bounded $b$,
\[
 \int_\R\left|\int q(x)b(x,d)\delta(s-\Phi(x,d))\dd x\right|^2\dd s
 \le \pi R^2\|b(\cdot,d)\|_{L^\infty(B_R)}^2\|q\|_{L^2(\R^3)}^2 .
\]
For the second term Cauchy--Schwarz in $x$, followed by translation of
$s$ for each $x$, bounds its $L^2(J)$ norm by
$C\|q\|_{L^2(\R^3)}\sum_j\|\partial_t r_j\|_{L^2((-8R,8R)\times B_R)}$.
Finally on $J$,
\[
 \partial_s(F_1*F_2)=\beta_1 F_2(s-\phi_1)+(\partial_t r_1)*F_2 .
\]
On the relevant time interval $\|F_2\|_{L^\infty((-8R,8R)\times B_R\times\Sph)}\le C\eps$.
Young's inequality in time for each $x$ and the $L^2((-8R,8R)\times B_R)$ bound on
$\partial_t r_1$ give an $L^2(J\times B_R)$ bound $C\eps^2$ for this
expression. Integrate against $q$ and then take the $L^2(\Sph)$ norm in $d$.
\end{proof}

\subsection{Coercivity and a time derivative bound}
\begin{lemma}\label{main}
There exist $c_0,C>0$ uniform for the above class such that
\begin{equation}\label{coercive}
 c_0\|q\|_{L^2(\R^3)}\le\|M\|_{L^2(Y_b)}\le C\|q\|_{L^2(\R^3)},\qquad
 \|\partial_s^3 M\|_{L^2(Y_b)}\le C\|q\|_{H^3(\R^3)}.
\end{equation}
\end{lemma}
\begin{proof}
For $\xi\ne0$ put $\omega=\xi/|\xi|$, $\Psi(x,\xi)=|\xi|\Phi(x,\omega)$ and
\[
 P_b f(\xi)=\int_{B_R} e^{i\Psi(x,\xi)}b(x,\omega) f(x)\dd x .
\]
Since $q,a,\Phi$ are real, Plancherel and polar coordinates give
\begin{equation}\label{polar}
 \|\partial_s^j M\|_{L^2(Y_b)}^2=\pi^{-1}
 \int_{\R^3}|\xi|^{2j}|P_a q(\xi)|^2\dd\xi,\qquad j=0,3 .
\end{equation}
For $j=0$ we adapt the argument of \cite[Proposition 4.1]{SU}.
We give the details for the product amplitude used here.

Set
\[
 \eta(x,y,\xi)=\tfrac12\int_0^1\nabla_x\Psi(y+t(x-y),\xi)\dd t .
\]
Then $\Psi(x,\xi)-\Psi(y,\xi)=2(x-y)\cdot\eta$. For $x,y\in B_{2R}$,
$\eta-\xi$ is homogeneous of degree one with $C^8$ norm $O(\eps)$ on the
unit sphere jointly in $x,y,\xi/|\xi|$. Its extension by zero at the origin
is Lipschitz in $\xi$ with constant $C\eps$. Hence the map $\xi\mapsto\eta$
is globally invertible by contraction, smooth away from zero.
Write $\xi=\Xi(x,y,\eta)$. Implicit differentiation on the sphere and
homogeneity give $\Xi-\eta=O(\eps)$ in $C^8$ there and
$|\det\partial_\eta\Xi|-1=O(\eps)$ in $C^7$ there.

Choose a smooth compactly supported radial function $\zeta$ equal to one
near zero, with $0\le\zeta\le1$. In the quadratic form
$\int\zeta(\xi/L)|P_a f|^2\dd\xi$ change variables to $\eta$. The new amplitude
\[
 \zeta(\Xi/L)a(x,\Xi/|\Xi|)a(y,\Xi/|\Xi|)|\det\partial_\eta\Xi|
\]
differs from $\zeta(\eta/L)$ by $O(\eps)$ in $C^7_{x,y}$, uniformly in
$L>0$ and $\eta\ne0$. This follows from $|\Xi|\asymp|\eta|$ and the
chain rule on $|\eta|\lesssim L$. Multiply this difference by fixed smooth
cutoffs in $x,y$ supported in $B_{2R}$ and equal to one on $B_R$.
Its Fourier series on a larger product cube has coefficients
$h_{p,\ell}(\eta)$ bounded by $C\eps(1+|p|+|\ell|)^{-7}$, $p,\ell\in\mathbb Z^3$,
by seven integrations by parts in a largest coordinate. Each term in the
quadratic form is bounded by $C\|h_{p,\ell}\|_{L^\infty(\R^3)}\|f\|_{L^2(\R^3)}^2$ by
Cauchy--Schwarz and Plancherel applied to two translates of the Fourier
transform of $f$ at $2\eta$. The series is summable in six dimensions.
For the reference amplitude the limiting integral is
$(2\pi)^3 2^{-3}\|f\|_{L^2(\R^3)}^2$. Fatou's lemma first gives the upper bound,
then dominated convergence yields
\[
 \left|\|P_a f\|_{L^2(\R^3_\xi)}^2-\pi^3\|f\|_{L^2(\R^3)}^2\right|\le C\eps\|f\|_{L^2(\R^3)}^2 .
\]
This proves the first assertion of \eqref{coercive} for small $\eps$.

To prove the second, observe that any $b$ with bounded $C^4_x$ norm
uniform in $\omega$ on $B_{2R}$ gives a bounded $P_b$. Indeed $a$ is
bounded away from zero. Extend $b/a$ using a fixed spatial cutoff equal to
one on $B_R$ and expand on a cube as
$\sum_{p\in\mathbb Z^3}b_p(\omega)e^{i\lambda p\cdot x}$, where $\lambda$
is fixed by the cube. Then
$\|b_p\|_{L^\infty(\Sph)}\le C\|b\|_{L^\infty(\Sph;C^4(B_{2R}))}(1+|p|)^{-4}$.
Apply the upper bound for $P_a$ to $e^{i\lambda p\cdot x}f$ and sum.
Now let $V=\nabla_x\Phi/|\nabla_x\Phi|^2$. Since
$V\cdot\nabla_x e^{i\Psi}=i|\xi|e^{i\Psi}$, three integrations by parts give
\[
 (i|\xi|)^3 P_a q=\sum_{|\nu|\le3}P_{b_\nu}(\partial^\nu q),\qquad
 \sum_{|\nu|\le3} b_\nu\partial^\nu q=
 [-\diver_x(V\,\cdot\,)]^3(aq).
\]
There are no boundary terms. The $C^7$ bound for $a$ and $C^9$ bound
for $\Phi$ give the required uniform $C^4_x$ bounds for the $b_\nu$.
Equation \eqref{polar} now proves the claim.
\end{proof}

\subsection{Proof of the backscattering estimate}
\begin{proof}[Proof of Theorem~\ref{thm:back}]
Let $0\le\chi\le1$ be smooth, supported in $J$, equal to one on $I$.
By Lemma~\ref{local} the global identity
\[
 M=\chi\Obs-\chi E
\]
holds after extending $\chi E$ by zero. We apply the decomposition only to the low-frequency
part of $M$. For $U>0$, Lemmas~\ref{local} and~\ref{main} give
\begin{align*}
 c_0\|q\|_{L^2(\R^3)}
 &\le \|S_U M\|_{L^2(Y_b)}+\|(1-S_U)M\|_{L^2(Y_b)}\\
 &\le \|S_U(\chi\Obs)\|_{L^2(Y_b)}+C\eps\|q\|_{L^2(\R^3)}+(2/U)^3\|\partial_s^3 M\|_{L^2(Y_b)}\\
 &\le \|S_U(\chi\Obs)\|_{L^2(Y_b)}+C\eps\|q\|_{L^2(\R^3)}+C U^{-3}\|q\|_{H^3(\R^3)}.
\end{align*}
Take $\eps_0$ small enough that $C\eps_0\le c_0/4$. Apply Proposition~\ref{reduction} with
$m=0$, $N=3$, $\eta_0=c_0/4$ and error bound $\delta_K\ge b_K$. Absorb both small multiples of
$\|q\|_{L^2(\R^3)}$. The $C^9$ neighborhood gives a uniform $H^3$ bound for $q$ and keeps the speeds
bounded away from zero. We obtain \eqref{backresult} by \eqref{compare} and by letting
$\delta_K$ decrease to $b_K$. This argument requires no time derivatives of $E$.
\end{proof}

\section{Concluding remarks}
A repeated meeting can reduce the length of the object covector without decreasing the
temporal frequency. In the full-aperture problem this comparison gives a linear estimate in a
weak norm for every compact nontrapping family. A suitable choice of incident directions
or a spatial weight can remove this loss. Whether a linear $L^2$ data term holds for every
such family remains open in this argument. In particular the geometric obstruction in
Appendix~\ref{app:radial} concerns only the choice of angles.

For backscattering, the small perturbation assumption controls both the global change of
variables in \eqref{polar} and the remainder of the leading pulse. An extension to large
contrasts would require estimates that handle several arrivals with a single angular
variable. Finally, the continuation in Lemma~\ref{horizontal} uses a real interval of
positive length. It does not treat a single high wavenumber in three dimensions.

\clearpage
\appendix
\section{An open dense class of nontrapping speeds}\label{app:dense}

For $z=(x,\nu)\in Z=X\times\Sph$ and the directions in Assumption~\ref{as:angle}, put
\begin{equation}\label{H}
 H_c(z,w,t)=\gamma_c(t;x,v_+)-\gamma_c(-t;x,v_-).
\end{equation}
A tilt is admissible if \eqref{angle} holds. We prove that $\Vcal$ is open
and dense in $\Ncal$. After a local test we vary the speed to rule out
simultaneous failures of three choices of $w$ over the five-dimensional set $Z$.
\subsection{Openness and a sufficient condition}
For $c\in\Ncal$ and all nearby speeds there is a common $T$ after which every
geodesic starting in $X$ is outside $X$ in either time direction. Indeed each reference ray
reaches the exterior of a larger ball pointing strictly outward in finite time. This persists
on a neighborhood, and a finite subcover suffices. Exterior straight lines cannot return
after outward exit. In particular small perturbations supported inside $B_R$ preserve
nontrapping. For $|w|\le1/2$ the expansion
\[
 H_c(z,w,t)=2c(x)\sqrt{1-|w|^2}\,t\nu+O(t^2)
\]
excludes $0<|t|\le t_0$ uniformly. Thus relevant times lie in a fixed compact set
$I=\{t:t_0\le |t|\le T\}$. Absence of meetings in $X$ persists by compactness. Extend each
chosen tilt smoothly in a local frame of $\nu^\perp$ and cover $Z$ by finitely many such
neighborhoods. This proves openness of $\mathcal V$.

\paragraph{An explicit test for a given metric.}
At zero tilt a nontrivial meeting is a self-intersection of a single ray. The two velocities
there cannot agree, by nontrapping, or be opposite, by reversibility. In particular $H_t\ne0$
and there are finitely many such times. Here $H_t(t_i)=\partial_t H_c(z,0,t_i)$ at a return
time $t_i$. For each such time let $P_i^\perp$ be projection onto $H_t(t_i)^\perp$. A sufficient
condition at $z$ is
\begin{equation}\label{test}
 P_i^\perp D_w H_c(z,0,t_i)\ne0\quad\text{as a linear map for every return }i.
\end{equation}
Indeed choose one direction of tilt outside the finite union of the kernels. Solve the
component along $H_t(t_i)$ for $t$ by the implicit function theorem. The derivative of the
projected residual along that tilt is nonzero, so all small nonzero tilts on this line remove
every return. Compactness excludes new ones. The matrix $D_w H_c$ is obtained from the
difference of Jacobi fields with initial variations $c(x)\dot w$ and $-c(x)\dot w$ at signed
times $t_i,-t_i$.

\subsection{Moving a meeting point}
\begin{lemma}\label{control}
Suppose the first leg of a meeting has an interior subarc inside $B_R$ traversed only once,
disjoint from the other leg and from any other segments to be held fixed. Suppose this arc is
sufficiently close in travel time to the endpoint. Two smooth conformal perturbations in a
tube there, together with varying the signed meeting time, give surjective differential onto
$\R^3$ for \eqref{H}.
\end{lemma}
\begin{proof}
Write $g=g_c$. Use positive travel time $s=|t|$ and absorb the sign into the two initial velocities. Denote
the first path by $\gamma$, its final velocity by $V$, and the other final velocity by $U$.
At a meeting $V\ne U$, since uniqueness backwards would identify the initial velocities,
which differ. Thus $g(V,V-U)>0$. The time derivative supplies $V-U$ up to sign.

For $g_\lambda=e^{2\lambda h}g$, choose $h$ zero on the arc with prescribed smooth normal
gradient supported in its interior. This is possible in tubular coordinates by taking a
linear function of the normal coordinates times a cutoff. The initial state is unchanged. The
first variation $J$ has zero initial data and satisfies
\[
 \nabla_s^2J+\mathrm{Rm}(J,\dot\gamma)\dot\gamma
 =\nabla_g h-2\,dh(\dot\gamma)\dot\gamma=\nabla_g h
\]
along the ray, by the conformal connection formula.

Indeed, the connection variation and initial conditions are
\[
 \left.\partial_\lambda\nabla^{g_\lambda}_A B\right|_0
 =dh(A)B+dh(B)A-g(A,B)\nabla_g h,\qquad
 J(0)=\nabla_sJ(0)=0.
\]
The tube misses the initial point. Use a parallel
orthonormal normal frame $E_1,E_2$. Write $s_*=|t|$ and let $K(s,r)$ be the
normal Jacobi matrix with $K(r,r)=0$ and $\partial_s K(r,r)=I$.
Taylor expansion in the homogeneous equation gives, uniformly for $r$ close
to $s_*$,
\[
 K(s_*,r)=(s_*-r)I+O((s_*-r)^3).
\]
Fix an interior point $s_0$ of the available terminal subarc so that
$K(s_*,s_0)$ is invertible. Take smooth unit-mass bumps $\omega_n$
supported on that subarc with supports shrinking to $s_0$. Choose the
two conformal variations with normal gradients $\omega_n E_i$. The two
normal columns of the endpoint differential form the matrix
\[
 B_n=\int_0^{s_*}K(s_*,r)\omega_n(r)\dd r
 \longrightarrow K(s_*,s_0).
\]
In the frame $(E_1,E_2,V)$ at the endpoint the full determinant, including
variation of the signed time, is
\[
 \pm\det B_n\,g(V,V-U)=\pm\det B_n\,\big(1-g(V,U)\big)\ne0
\]
for sufficiently large $n$. The other paths are unchanged because the
supports of the variations miss them.
\end{proof}

\subsection{Density by three simultaneous tests}
Fix $c\in\mathcal N$ and $z_0=(x,\nu)$. If zero tilt is admissible there is an open set on which that choice works. Otherwise $x$ is interior. At the boundary at least one half of a straight
outgoing or tangent ray never returns to $X$. Each zero-tilt meeting point is also interior,
since the geodesic segment between its two visits stays inside the ball and a boundary visit
would force exterior escape in one direction.

\paragraph{Availability of arcs.}
At each zero-tilt meeting the paths are the two halves of a single geodesic taken in opposite
time directions from $x$. On a finite segment, all distinct equal-position pairs of a
nontrapped geodesic have linearly independent velocities. Indeed parallel unit velocities
would be equal or opposite. The pairs are isolated by the rank-two derivative of the
difference map and cannot accumulate at the time diagonal by short-time injectivity. Hence
there are only finitely many. Choose a small closed arc on the first leg near its endpoint
avoiding these intersections and $x$, with a slightly larger embedded arc still free of
intersections. A thin tube about the smaller arc is separated from the rest of both paths
outside the larger arc. Use a terminal interval short enough for Lemma~\ref{control}. This
property persists for nearby tilts and meeting times by $C^1$ dependence and compact
separation. There are finitely many signed returns at zero tilt. Thus, for all sufficiently
small tilts, each relevant meeting has such a first-leg arc. The arc need only lie within the short terminal interval.

\paragraph{Independence of the three pairs.}
At $z_0$ choose three sufficiently small tilts $w_i$, $1\le i\le3$, so no complete unoriented
geodesic of one pair belongs to another pair. For any previously chosen complete ray, visits
to $x$ occur in bounded time and are isolated, so it forbids only finitely many initial
directions including their negatives. Both maps $w\mapsto v_\pm$ are injective on the tilt
disk. This proves the selection claim. Extend the three tilts locally in $z$.

For any simultaneous triple of meetings at $z_0$, segments from different pairs intersect
only finitely many times. A tangency would identify their complete unoriented rays. Shrink or
move each available subarc within its open interval to avoid all the other segments. The
three tubes can now be disjoint. The six perturbations from Lemma~\ref{control} and the three
time derivatives give a block diagonal differential of rank nine for
\begin{equation}\label{triple}
 (H_{c'}(z,w_i(z),t_i))_{i=1}^3\in(\R^3)^3.
\end{equation}
Indeed, order the variables in three groups, each consisting of the two
conformal parameters from Lemma~\ref{control} and the corresponding time.
If $B_i$ denotes the resulting three-by-three block, the differential in
these nine variables is
\[
 \begin{pmatrix} B_1&0&0\\0&B_2&0\\0&0&B_3 \end{pmatrix},
 \qquad \det B_1\det B_2\det B_3\ne0.
\]
The off-diagonal blocks vanish because the corresponding rays avoid the tubes.
All tubes miss $x$, so the initial velocities are fixed as well.

The perturbations can depend on the triple. Compactness of the time set permits one finite
list covering every triple at $z_0$. If there is no triple, this absence already persists
locally.

\paragraph{Finite-dimensional parameter argument.}
By openness of the rank condition the same list works for all simultaneous meetings in $X$
near $z_0$ and for nearby speeds. Otherwise a sequence of failing triples would have a limit
triple at $z_0$ by compactness of $I^3$ and closedness of $X$. Choose a finite cover of $Z$
by such neighborhoods with smaller compact cores still covering $Z$. Combine the finitely
many smooth metric perturbations into
\[
 c_\lambda=c\exp\left(-\sum_{j=1}^P\lambda_j h_j\right),\qquad
 \lambda\in\R^P .
\]
For small $\lambda$ each triple map is a submersion at all relevant zeros over its core,
since the indicated minors remain nonzero. Extra parameter columns do not reduce rank. In
neighborhoods of these zeros take the variables in open coordinate sets, extending past the
boundaries of the cores and time intervals. The implicit function theorem places the relevant
zeros inside smooth manifolds of dimension
\[
 P+\underbrace{5}_{z}+\underbrace{3}_{t_1,t_2,t_3}-\underbrace{9}_{\text{equations}}=P-1.
\]
Their projections to $\R^P$ have Lebesgue measure zero by Sard's theorem, using a countable
chart cover. There are finitely many cores. Hence arbitrarily small parameter values avoid
every simultaneous triple, so at least one tilt works at each $z$. If all cores were already
good there is nothing to perturb. This proves density in the stated topology.

\clearpage
\section{A radial example with repeated meetings for every tilt}\label{app:radial}
The following construction separates the two hypotheses in Theorem~\ref{thm:full}. We give a
speed in $\Ocal$ for which the choice of angles fails even when the tilt range in \eqref{angle}
is enlarged to $|w|<1$.
Take $0<200r_*<R$. Choose a smooth logarithmic slope
\[
 h(r)=r b'(r)/b(r)\in(0,1],\quad h=\alpha=1/100\text{ on }[r_*,100r_*],
 \quad h=1\text{ near 0 and for }r\ge 200r_* .
\]
Integrate from $b(200r_*)=200r_*$ and set $c(r)=r/b(r)$. The speed is constant near zero and
one outside the prescribed ball. In the radial distance $d\rho=dr/c(r)$, $\rho(0)=0$,
\[
 g=d\rho^2+b(r(\rho))^2d\Omega^2,\qquad db/d\rho=h>0.
\]
The function $\phi=\rho^2/2$ has Hessian eigenvalues $1,\rho h/b,\rho h/b$, positive also at
zero by smooth extension. Hence the metric is nontrapping (strict uniform convexity on
compact balls precludes a ray staying there), and Theorem~\ref{thm:full} applies.

Fix $|x|=r_*$ and $\nu\perp x$. Allow any $|w|<1$ in the tilt formula, covering all unit
pairs whose sum points in direction $\nu$. At positive time the two actual directions
$v_+,-v_-$ have equal radial component. Thus both rays have the same radial evolution and the
same unsigned angular advance in their respective planes. Write $p=\beta b(r_*)$ for their
angular momentum, $0<\beta\le1$. The strict inequality $\beta>0$ follows from the nonzero tangential
component along $\nu$. With orientation chosen in each plane, the equations are
$\dot\rho^2=1-p^2/b^2$ and $\dot\varphi=p/b^2$.

Choose the common time sign so that both paths initially travel inward or are tangent. Since $b$ increases from zero, the turning point is determined by $b=p$. On the
inward and returning parts up to $r_*$ their total angle is
\[
 2\int_p^{b(r_*)}\frac{p\,db}{h(r(b))b\sqrt{b^2-p^2}}\ge 2\arccos \beta .
\]
The turning point is simple since $db/d\rho=h>0$, and for $\beta=1$ this integral is zero. Between $r_*$ and
$100r_*$ we have $b(r)=b(r_*)(r/r_*)^\alpha$. Thus the additional angle is at least
\[
 \int_{r_*}^{100r_*}\frac{p}{r\sqrt{b(r)^2-p^2}}\dd r
 \ge \beta\,100^{-\alpha}\log100>\pi \beta.
\]
Since $2\arcsin \beta\le\pi \beta$, the total exceeds $\pi$. At angle $\pi$ both paths are on the
same opposite radial half-line at the same radius and time. Thus all tilts give another
meeting. Reversing the sign of $\nu$ gives the same argument. For $w=0$ this is a
self-intersection. The infinitesimal rotation about the radial axis through $x$ is a nonzero
Jacobi field vanishing at $x$ and the opposite meeting, so conjugate points also occur.

This proves $\mathcal V\ne\mathcal N$ but gives no instability example. The segment with
coincident endpoints just constructed has positive length. For all nearby speeds the segment
between the same parameter times stays inside $B_R$ and remains nonminimizing, since its
endpoints are close and can be joined by a short segment. Thus the open dense result also
reaches nonsimple speeds. In particular, the example does not require the exact
self-intersection to persist under arbitrary perturbations.
\clearpage
\phantomsection
\pdfbookmark[1]{References}{refs}

\end{document}